\documentclass[reqno,11pt,a4paper]{amsart}
\usepackage{graphicx} % Required for inserting images
\usepackage{amsfonts, amscd, epsfig, amsmath, amssymb,enumerate,bm}
\usepackage{color}
\usepackage{mathrsfs}
\usepackage[margin=3cm]{geometry}
\usepackage[colorlinks=true,linkcolor=blue,citecolor=magenta]{hyperref}
\usepackage[displaymath, mathlines,pagewise]{lineno}
\usepackage{setspace}
\numberwithin{equation}{section}

\newtheorem{theorem}{Theorem}[section]
\newtheorem{lemma}[theorem]{Lemma}
\newtheorem{proposition}[theorem]{Proposition}

\newtheorem{remark}[theorem]{Remark}
\newtheorem{definition}[theorem]{Definition}

\newcommand{\E}{\mathbb{E}}
\newcommand{\Pbb}{\mathbb{P}}
\newcommand{\R}{\mathbb{R}}
\newcommand{\Z}{\mathbb{Z}}

\title[Sample path moderate deviation principles for the occupation time]{Sample path moderate deviation principles for the occupation time of the symmetric exclusion process with long jumps}

\author{Xiaofeng Xue}
\address{School of Mathematics and Statistics, Beijing Jiaotong University, Beijing 100044, China.}
\email{xfxue@bjtu.edu.cn}

\author{Linjie Zhao}
\address{School of Mathematics and Statistics \& Hubei Key Laboratory of Engineering Modeling and Scientific Computing, Huazhong University of Science and Technology, Wuhan 430074, China.}
\email{linjie\_zhao@hust.edu.cn}


\begin{document}

\maketitle

\begin{abstract}
We study the symmetric simple exclusion process on the $d$-dimensional integer lattice with long jumps, starting from equilibrium measures. We establish moderate deviation principles for the occupation time of the process. When the scaling limit of the occupation time is fractional Brownian motion, our proof strategy relates the occupation time to the density fluctuation field at the moderate deviation scale; when the limit is standard Brownian motion, we apply the exponential martingale method. Along the way, we establish a long-jump version of the flow lemma in [Jara and Menezes, \emph{arXiv:1810.09526}], which is of independent interest.
\end{abstract}

\section{Introduction}

In this paper, we investigate the symmetric simple exclusion process (SSEP) with long jumps on $\mathbb{Z}^d$. In this dynamics, particles perform continuous-time random walks according to the transition rate $p(x) = C_0^{-1} |x|^{-d-\alpha}$, subject to the exclusion rule that allows at most one particle per site. Here, $\alpha > 0$ is a parameter and $C_0 = \sum_{x \neq 0} |x|^{-d-\alpha}$ is the normalizing constant. This model was introduced by Jara \cite{jara2008longjumps} to derive fractional diffusion equations from interacting particle systems and has since attracted much attention (see, e.g., \cite{gonccalves2018density,bernardin2016occupation}).

An additive functional of the exclusion process is defined by
\[
\Gamma_f(t) = \int_0^t \bar{f}(\eta_s) \, ds,
\]
where $f$ is a local function on the state space and $\bar{f}$ denotes its centered counterpart with respect to the invariant measure. The fluctuations of $\Gamma_f(t)$ were first analyzed by Kipnis and Varadhan \cite{kipnis1987fluctuations,kipnis1986central} and have subsequently been studied across various settings \cite{bernardin2004fluctuations,gonccalves2013scaling,li2008upper,sethuraman1996central,sethuraman2000central,sethuraman2006centralcor,sethuraman2006superdiffusivity,seppalainen2003transience}. Large deviations for the additive functional of the exclusion process were later established by Landim \cite{landim1992occupation} and Chang, Landim, and Lee \cite{chang2004occupation}. The goal of the present paper is to study its moderate deviations.

The moderate deviation principle (MDP) characterizes asymptotic behavior at an intermediate scale between the central limit theorem and the large deviation principle. Let $\{\mathcal{X}_n\}_{n \geq 1}$ be a sequence of random elements taking values in a Banach space $\mathcal{B}$. Suppose there exist positive sequences $\{c_n\}_{n \geq 1}$, $\{h_n\}_{n \geq 1}$, and a deterministic element $x_0 \in \mathcal{B}$ such that $\lim_{n \to \infty} c_n / h_n = 0$, $\mathcal{X}_n / h_n$ converges weakly to $x_0$, and $(\mathcal{X}_n - h_n x_0)/c_n$ converges weakly to a Gaussian random element in $\mathcal{B}$ as $n \to \infty$. Roughly speaking, $\{\mathcal{X}_n\}_{n \geq 1}$ satisfies an MDP if there exists a rate function $I : \mathcal{B} \to [0, +\infty]$ such that
\[
\mathbb{P}\left(\frac{\mathcal{X}_n - h_n x_0}{g_n} \approx x\right) \approx \exp\left\{-\frac{g_n^2}{c_n^2} I(x)\right\}
\]
as $n \to \infty$ for any $x \in \mathcal{B}$ and any positive sequence $\{g_n\}_{n \geq 1}$ satisfying
\[
\lim_{n \to \infty} \frac{c_n}{g_n} = \lim_{n \to \infty} \frac{g_n}{h_n} = 0.
\]
MDPs are widely used in statistical inference. For example, if $x_0$ is an unknown parameter estimated by $\mathcal{X}_n / h_n$, then for any given $b > 0$, the ball
\[
\left\{ y \in \mathcal{B} : \left\| y - \frac{\mathcal{X}_n}{h_n} \right\|_{\mathcal{B}} \leq \frac{b g_n}{h_n} \right\}
\]
serves as a confidence region for $x_0$ with asymptotic confidence level
\[
1 - \exp\left\{ -(1 + o(1)) \inf \{ I(x) : \|x\|_{\mathcal{B}} > b \} \frac{g_n^2}{c_n^2} \right\},
\]
which follows from the contraction principle. Notably, this confidence region enjoys two desirable properties simultaneously: its confidence level converges to $1$ while its diameter shrinks to $0$ as $n \to \infty$. For further statistical applications of MDPs, we refer to \cite{BuXue2020SIS, Gao2013AOS, GXZ2018AOS, GaoZhao2011AOS}.

Moderate deviations for the additive functional of the exclusion process were recently investigated by Gao and Quastel \cite{gao2025deviation,gao2024moderate}, who established the single-time MDP for the symmetric simple exclusion process on $\mathbb{Z}^d$. Their results were subsequently extended to sample-path MDPs for the SSEP on regular trees by the first author \cite{xue2026equilibrium,xue2025central} and on $\mathbb{Z}$ by the second author \cite{zhao2025moderate}. In this article, we establish the sample-path MDP for the occupation time of the exclusion process with long jumps (see Theorem \ref{thm mdp occu}). 

Compared with existing literature, our work introduces two main contributions. First, we extend the MDP framework from nearest-neighbor dynamics to the long-jump setting. The principal challenge here lies in estimating the energetic cost of transporting a particle between distant sites. To overcome this, we establish a long-jump analogue of the flow lemma of Jara and Menezes \cite{jara2018non}, which is of independent interest (see Proposition \ref{prop: flow}). Second, we extend the MDP from fixed-time marginals to the full sample-path level on the $d$-dimensional integer lattice $\mathbb{Z}^d$.

Depending on the interplay between the dimension $d$ and the jump parameter $\alpha$, the scaling limit of the occupation time is either standard Brownian motion or fractional Brownian motion (see Proposition \ref{prop: CLT}). In the Brownian regime, our proof relies on the exponential martingale method. In the fractional Brownian regime, we relate the occupation time directly to the density fluctuation field of the process; the desired result then follows from the MDP for the density fluctuation field via the contraction principle.

Finally, we note that MDPs have also been studied for other interacting particle systems. The first author \cite{Xue2021SPA} established the MDP for density-dependent Markov processes, including the contact process and the SIR epidemic model on complete graphs, and together with Yin \cite{XueYin2025POTA}, extended these results to epidemic models with vertex-dependent transition rates. Additionally, the second author \cite{Zhao2026mdpreaction} proved the MDP for a reaction-diffusion model.

\subsection{Organization of the article} In Section \ref{sec model}, we define the model rigorously and state our main results. Section \ref{sec ineqn} is devoted to establishing a moderate deviation inequality, which serves as a crucial ingredient throughout the proof. In Section \ref{sec exponential tightness}, we prove the exponential tightness of the occupation time. Finally, the fractional Brownian motion and standard Brownian motion limit regimes are treated in Sections \ref{sec fbm case} and \ref{sec bm case}, respectively.

\subsection{Notation} Let $\{a_N\}_{N \geq 1}$ and $\{b_N\}_{N \geq 1}$ be two positive sequences.
\begin{itemize}
	\item Denote $a_N \lesssim b_N$ if there exists some constant $C$ independent of $N$ such that $a_N \leq C b_N$.
	\item  Denote $a_N \ll b_N$ if $\limsup_{N \rightarrow \infty} a_N / b_N = 0$.
	\item Denote $a_N \sim b_N$ if $\lim_{N \rightarrow \infty} a_N / b_N$ exists and lies in $(0,\infty)$.
\end{itemize}

\section{Model and Results}\label{sec model}

The state space of the exclusion process is $\Omega:= \{0,1\}^{\Z^d}$.  For any configuration $\eta \in \Omega$ and any site $x \in \Z^d$, $\eta (x) = 1$ means that site $x$ is occupied, and $\eta(x) = 0$ means  empty.  A function $f: \Omega \rightarrow \R$ is called local if its value depends only on $\{\eta (x), x \in A\}$ for some finite subset $A \subset \Z^d$. The infinitesimal generator $L$ of the exclusion process  acts on local functions $f: \Omega \rightarrow \R$ as
\[L f (\eta) = \frac{1}{2}\sum_{x,y \in \Z^d} p(y-x) [f(\eta^{x,y}) - f(\eta)],\]
where, for $\alpha > 0$, 
\[p(x) = C_0^{-1} |x|^{-d-\alpha}, \; x \neq 0, \quad {\rm and }\quad p(0) = 0.\]
Here, $C_0 = \sum_{x \neq 0} |x|^{-d-\alpha}$ is the normalizing constant, and $\eta^{x,y}$ is the configuration obtained from $\eta$ after swapping the values of $\eta(x)$ and $\eta(y)$, that is,
\[\eta^{x,y} (z) = \begin{cases}
	\eta(x), \quad &\text{if}\quad z = y,\\
	\eta(y), \quad &\text{if}\quad z = x,\\
	\eta(z), \quad &\text{otherwise}.
\end{cases}\]
 Note that we need $\alpha > 0$ so that $C_0$ is finite. 

For any $\rho \in [0,1]$, let $\nu_{\rho}$ be the Bernoulli product measure on $\Omega$ with density $\rho$,
\[\nu_\rho (\eta(x)=1) = \rho, \quad x \in \Z^d.\]
It is well known that $\nu_{\rho}$ is a reversible measure for the symmetric exclusion process \cite{liggettips}.   Throughout the article, we fix $\rho \in (0,1)$ and assume that the initial measure of the exclusion process is $\nu_{\rho}$. Let $\Pbb_\rho$ be the probability measure on the path space $\mathcal{D} ([0,\infty),\Omega)$, endowed with the Skorohod topology, associated with the exclusion process with generator $L$ starting from $\nu_{\rho}$. Denote by $\E_\rho$ the corresponding expectation.

We are interested in the occupation time of the exclusion process at the origin, which after centering is defined as
\[\Gamma (t) = \int_0^t \bar{\eta}_s (0) ds, \quad t > 0,\]
where $\bar{\eta}_s (0) = \eta_s (0) - \rho$.

\subsection{Invariance principles} In this subsection, we recall invariance principles for the occupation time of the exclusion process obtained by Bernardin, Gon{\c c}alves and Sethuraman \cite{bernardin2016occupation}. Denote by $\sigma_t^2$ the variance of the occupation time $\Gamma (t)$ under $\Pbb_\rho$,
\[\sigma_t^2 = \E_\rho \Big[ \Gamma(t)^2\Big].\]
The following result concerns about the order of the variance.

\begin{proposition}[{\cite[Theorem 2.8]{bernardin2016occupation}}]\label{prop sigma N} As $N \rightarrow \infty$,
\begin{itemize}
	\item[(i)] for $d=1$,
	\[\sigma_N^2 \sim \begin{cases}
		N, \quad &\text{if}\quad \alpha < 1,\\
		N\log N, \quad &\text{if}\quad \alpha = 1,\\
		N^{2-\frac{1}{\alpha}}, \quad &\text{if} \quad 1 < \alpha < 2,\\
		N^{3/2} (\log N)^{-1/2}, \quad &\text{if}\quad \alpha =2,\\
		N^{3/2}, \quad &\text{if}\quad \alpha > 2;\\
	\end{cases}\]
	\item[(ii)] for $d=2$,
	\[\sigma_N^2 \sim \begin{cases}
		N, \quad &\text{if}\quad \alpha < 2,\\
		N\log \log N, \quad &\text{if}\quad \alpha = 2,\\
		N \log N, \quad &\text{if}\quad \alpha > 2;\\
	\end{cases}\]
	\item[(iii)] for $d \geq 3$,
	\[\sigma_N^2 \sim N.\]
\end{itemize}
\end{proposition}

Below, we fix a time horizon $T > 0$.  Let $\mathcal{C} ([0,T])$ be the space of continuous functions on $[0,T]$ endowed with the uniform topology. The following invariance principles for the occupation time  hold.

\begin{proposition}[{\cite[Theorem 2.11]{bernardin2016occupation}}]\label{prop: CLT}
As $N \rightarrow \infty$,
\begin{itemize}
	\item[(i)] if $d=1, \alpha \leq 1$ or $d \geq 2$, then \[ \{ \sigma_N^{-1} \Gamma (Nt), 0 \leq t \leq T\} \Rightarrow \{\mathbb{B} (t), 0 \leq t \leq T\};\]
	\item[(ii)] if $d=1, 1 < \alpha < 2$, then \[\{ \sigma_N^{-1} \Gamma (Nt), 0 \leq t \leq T\} \Rightarrow\{\mathbb{B}_{1-1/(2\alpha)} (t), 0 \leq t \leq T\};\]
	\item[(iii)]  if $d=1, \alpha \geq 2$, then \[\{ \sigma_N^{-1} \Gamma (Nt), 0 \leq t \leq T\} \Rightarrow \{\mathbb{B}_{3/4} (t), 0 \leq t \leq T\}.\]
\end{itemize}
Above,  the convergence  holds in the space $\mathcal{C} ([0,T])$, and $\mathbb{B}_H (\cdot)$ is the fractional Brownian motion with Hurst index $H$ for $H \in (0,1)$.
\end{proposition}

\subsection{Moderate deviations} The aim of this article is to study moderate deviations for the occupation time. For that purpose, we  first fix a sequence of positive reals $\{a_N\}_{N \geq 1}$ such that
\[1 \ll a_N \ll N/\sigma_N.\]
The rescaled occupation time is defined as
\[\Gamma^N (t) = \frac{1}{a_N \sigma_N} \Gamma (Nt), \quad t > 0.\]
Note that if $a_N = 1$, then we are in the regime of fluctuations; if $a_N = N/\sigma_N$, then we are in the regime of large deviations. Thus, the scaling of moderate deviations lies between the fluctuations and the large deviations.

Before stating the main results, we need to introduce the moderate deviation rate functions of the occupation time depending on whether the limit is Brownian motion or fractional Brownian motion.

{\it The Brownian motion limit case.}  This corresponds to the case $d=1,\alpha \leq 1$ or $d \geq 2$. Let $\mathcal{G}_1$ be the family of functions in $\mathcal{C} ([0,T])$ whose derivatives exist and belong to $L^2 ([0,T])$. For $\gamma \in \mathcal{C} ([0,T])$, define the rate function as
\[\mathcal{I}_{d,\alpha} (\gamma) = \begin{cases}
	\frac{1}{2} \int_0^T [\gamma^\prime (t)]^2 dt, \quad &\text{if} \quad \gamma \in \mathcal{G}_1;\\
	+\infty, \quad &\text{otherwise.}
\end{cases} \]
Above, $\gamma^\prime$ is the usual derivative of $\gamma$. Recall that $\mathcal{I}_{d,\alpha}$ is the large deviation rate function of the standard Brownian motion.

{\it The fractional Brownian motion limit case.} It remains to introduce the rate function when $d=1,\alpha > 1$. Recall that the fractional Brownian motion with Hurst index $H \in (0,1)$ has the following representation: for $t \geq 0$,
\[\mathbb{B}_H (t) = \int_0^t K_H (t,s) d \mathbb{B} (s),\]
where the kernel $K_H$ is explicitly given by
\[K_H(t, s)=\left\{\begin{array}{ll}
	\sqrt{\frac{H(2 H-1)}{\int_0^1(1-x)^{1-2 H} x^{H-\frac{3}{2}} d x}} s^{\frac{1}{2}-H} \int_s^t(u-s)^{H-\frac{3}{2}} u^{H-\frac{1}{2}} d u  &\text { if } H>\frac{1}{2}, \\
	\sqrt{\frac{2 H}{(1-2 H) \int_0^1(1-x)^{-2 H} x^{H-\frac{1}{2}} d x}} \\
\quad \times \left[\left(\frac{t}{s}\right)^{H-\frac{1}{2}}(t-s)^{H-\frac{1}{2}}-\left(H-\frac{1}{2}\right) s^{\frac{1}{2}-H} \int_s^t u^{H-\frac{3}{2}}(u-s)^{H-\frac{1}{2}} d u\right] &\text{if } H < \frac{1}{2}.
\end{array} \right.\]
See \cite[Proposition 2.5, Chapter 2]{nourdin2012selected} for example.  Let $\mathcal{G}_H$ be the family of functions $\gamma
\in \mathcal{C} ([0,T])$ such that there exists some function $\dot{\gamma} \in L^2 ([0,T])$ satisfying that
\[\gamma (t) = \int_0^t K_H(t,s) \dot{\gamma} (s) ds, \quad t \in [0,T]. \]
 For $\gamma \in \mathcal{C} ([0,T])$, define the rate function as
\[\mathcal{I}_{1,\alpha} (\gamma) = \begin{cases}
	\frac{1}{2} \int_0^T [\dot{\gamma} (t)]^2 dt, \quad &\text{if} \quad \gamma \in \mathcal{G}_H;\\
	+\infty, \quad &\text{otherwise,}
\end{cases} \]
where $H=3/4$ for $\alpha \geq 2$ and $H=1-1/(2\alpha)$ for $1 < \alpha < 2$. Note also that $\mathcal{I}_{1,\alpha}$ is actually the large deviation rate function of the fractional Brownian motion.

Now, we are ready to state the main result of the article. To make notations short, denote $\Gamma^N := \{\Gamma^N(t), 0 \leq t \leq T\}$.

\begin{theorem}\label{thm mdp occu}
As $N \rightarrow \infty$, the sequence of processes $\{\Gamma^N\}_{N \geq 1}$ satisfies the moderate deviation principles in the space $\mathcal{C} ([0,T])$, endowed with the uniform topology, with decay rate $a_N^2$ and with rate function $\mathcal{I}_{d,\alpha}$. That is, for any closed set $F \subset \mathcal{C} ([0,T])$ and for any open set $O \subset \mathcal{C} ([0,T])$,
\begin{align*}
	\limsup_{N \rightarrow \infty} \frac{1}{a_N^2} \log \mathbb{P}_\rho \Big(\Gamma^N \in F\Big) \leq - \inf_{\gamma \in F} \mathcal{I}_{d,\alpha} (\gamma),\\
	\liminf_{N \rightarrow \infty} \frac{1}{a_N^2} \log \mathbb{P}_\rho \Big(\Gamma^N \in O\Big) \geq - \inf_{\gamma \in O} \mathcal{I}_{d,\alpha} (\gamma).
\end{align*}
\end{theorem}

\section{Moderate deviation inequality}\label{sec ineqn}

 Let $f: \Omega \rightarrow \R$ be any local function. The aim of this section is to prove the following moderate deviation inequality.

\begin{proposition}\label{prop dev ineq}
	There exists some constant $C=C(f,d,\alpha)$ such that, for any $a \in \R$ and for any $N$,
	\[\log \E_\rho \Big[ \exp \Big\{ \frac{a}{\sigma_N} \int_{0}^{tN} \bar{f} (\eta_s) ds \Big\}\Big] \leq C  t(t+1) a^2,\]
	where $\bar{f} (\eta_s) = f (\eta_s) - E_{\nu_{\rho}} [f]$.
\end{proposition}

Since any local function $f$ on $\Omega$ can be written as a linear combination of the forms $\{\prod_{x\in A} \eta (x), A \subset \Z^d \; \text{finite}\}$, we only need to consider the case where $\bar{f} (\eta) = \prod_{x\in A} \bar{\eta} (x)$ for finite subset $A \subset \Z^d$.  For convenience, we present the proof below only for the case $A=\{0\}$, and the readers can check directly that the proof actually works for general finite subset $A$.

For any configuration $\eta$ and any positive integer $\ell$, we define the  average number of particles of the configuration $\eta$ in the box $\Lambda_\ell := \{1,2,\ldots,\ell\}^d$ as
\[\eta^\ell (0) := \frac{1}{\ell^d} \sum_{x \in \Lambda_\ell} \eta (x).\]
The proof of the proposition depends on the following two lemmas.

\begin{lemma}\label{lemma ineqn 1}
	There exists some constant $C = C (d,\alpha)$ such that, for any $a \in \R$,
	\[\log \E_\rho \Big[ \exp \Big\{  \sup_{0 \leq t \leq T}  \frac{a}{\sigma_N}  \int_0^{tN} (\eta_s (0)- \eta_s^\ell (0)) ds  \Big\} \Big]  \leq \frac{Ca^2TN}{\sigma_N^2} g_{d,\alpha} (\ell),
	\]
	where
	\begin{itemize}
		\item for $d=1$,
		\[g_{d,\alpha} (\ell) = \begin{cases}
			1 \quad &\text{if} \quad  \alpha < 1,\\
			\log \ell \quad &\text{if} \quad  \alpha = 1,\\
			\ell^{\alpha-1} \quad &\text{if} \quad  1 < \alpha < 2,\\
		\ell / \log \ell \quad &\text{if} \quad  \alpha = 2,\\
			\ell \quad &\text{if} \quad  \alpha > 2;
		\end{cases}\]
		\item for $d=2$,
		\[g_{d,\alpha} (\ell) = \begin{cases}
			1 \quad &\text{if} \quad  \alpha < 2,\\
			\log \log \ell, &\text{if} \quad \alpha=2,\\
			\log \ell \quad &\text{if} \quad  \alpha \geq 2;
		\end{cases}\]
		\item for $d > 3$,
		\[g_{d,\alpha} (\ell) = 1.\]
	\end{itemize}
\end{lemma}

\begin{lemma}\label{lemma ineqn 2}
	There exists some constant $C=C(\rho)$ such that, for any $a \in \R$,
	\[\log \E_\rho \Big[ \exp \Big\{ \frac{a}{\sigma_N} \int_0^{tN} (\eta_s^\ell (0) - \rho) ds \Big\} \Big]  \leq \frac{Ca^2t^2N^2}{\sigma_N^2 \ell^d}.
	\]
\end{lemma}

\begin{remark}
	We need the supremum over time in Lemma \ref{lemma ineqn 1}  so that  we can relate the occupation time to the empirical measure of the process in Section \ref{sec fbm case}.
\end{remark}

We are now ready to prove Proposition \ref{prop dev ineq} from Lemmas \ref{lemma ineqn 1} and \ref{lemma ineqn 2}.

\begin{proof}[Proof of Proposition \ref{prop dev ineq}] For any integer $\ell > 0$, by Cauchy-Schwarz inequality,
	\begin{multline*}
		\log \E_\rho \Big[ \exp \Big\{ \frac{a}{\sigma_N} \Gamma (tN)\Big\}\Big] \leq \frac{1}{2}\log \E_\rho \Big[ \exp \Big\{ \frac{2a}{\sigma_N} \int_0^{tN} \big(\eta_s (0) - \eta_s^\ell (0)\big)\,ds \Big\}\Big] \\
		+ \frac{1}{2} \log \E_\rho \Big[ \exp \Big\{ \frac{2a}{\sigma_N}  \int_0^{tN} \big(\eta_s^\ell (0) - \rho\big) \,ds\Big\}\Big].
	\end{multline*}
	Take $\ell $ such that
	\[\ell^{d} \leq \frac{N^2}{\sigma_N^2} \leq (2\ell)^d.\]
	By Lemmas \ref{lemma ineqn 1} and \ref{lemma ineqn 2}, we bound the last expression by
	\[C  a^2 \Big(\frac{N}{\sigma_N^2} g_{d,\alpha} (\ell) + 1\Big).\]
	We conclude the proof by noting that, for $N$ large enough, $\frac{N}{\sigma_N^2}g_{d,\alpha} (\ell)$ is bounded by some constant independent of $N$.
\end{proof}

\subsection{Proof of Lemma \ref{lemma ineqn 1}}\label{subsec pf lemma ineqn 1} Before proving Lemma \ref{lemma ineqn 1}, we first introduce the notion of flows.

\begin{definition}
	For any two probability measures $p_1 (\cdot)$ and $p_2 (\cdot)$ on $\Z^d$, we call  a function $\varphi: \Z^d \times \Z^d \rightarrow \R$  the flow connecting $p_1(\cdot)$ to $p_2 (\cdot)$ if it satisfies the following conditions:
	\begin{itemize}
		\item[(i)] for any $x,y \in \Z^d$,
		\[\varphi (x,y) = - \varphi (y,x);\]
		\item[(ii)] for any $x \in \Z^d$,
		\[\sum_{y \in \Z^d} \varphi (x,y)  = p_1 (x) - p_2 (x).\]
	\end{itemize}
\end{definition}

For any positive integer $\ell$, let $p_\ell$ be the uniform measure on $\Lambda_\ell$, that is, $p_\ell (x) = \ell^{-d}$ for $x \in \Lambda_\ell$, and $=0$ otherwise.   Let $\delta_0$ be the Delta measure on the origin.  The following result extends the flow lemma in \cite{jara2018non} from the nearest-neighbor case to the long jump case.

\begin{proposition}\label{prop: flow}
	There exists some flow $\varphi$ connecting the  measure  $\delta_0 $ to $p_\ell$ such that for any positive integer $\ell$, 
	\[\mathcal{E} (\varphi) := \sum_{x,y \in \Z^d} \varphi (x,y)^2 |y-x|^{d+\alpha} \leq C(d,\alpha) g_{d,\alpha} (\ell),\]
	where $g_{d,\alpha}$ was introduced in Lemma \ref{lemma ineqn 1}.
\end{proposition}

Now, we prove Lemma \ref{lemma ineqn 1}. We can first remove the supremum over time by using the Garsia-Rodemich-Rumsey inequality, see \cite{zhao2025moderate} or Section \ref{sec exponential tightness} for details. Then,   by Feynman-Kac formula, we bound
\begin{multline*}
	\log \E_\rho \Big[ \exp \Big\{ \frac{a}{\sigma_N} \int_0^{tN} (\eta_s (0)- \eta_s^\ell (0)) ds \Big\} \Big] \\
	\leq t N \sup_{f:\,\nu_\rho\text{-density}} \Big\{  \frac{a}{\sigma_N} \int (\eta (0)- \eta^\ell (0)) f (\eta)  \nu_{\rho}  (d \eta) - D (\sqrt{f}; \nu_{\rho})\Big\}.
\end{multline*}
Above, the supremum is taken over local functions $f: \Omega \rightarrow \R$ such that $f \geq 0, E_{\nu_{\rho}} [f] = 1$. The Dirichlet from $D (\sqrt{f}; \nu_{\rho})$ is defined as
\begin{align*}
	D (\sqrt{f}; \nu_{\rho}) &:= E_{\nu_{\rho}} \big[\sqrt{f} (-L) \sqrt{f}\big]\\
	&= \frac{1}{2} \sum_{x,y \in \Z^d} p(y-x) E_{\nu_{\rho}} \big[ \big(\sqrt{f (\eta^{x,y})} - \sqrt{f (\eta)}\big)^2 \big].
\end{align*}
Let $\varphi$ be the flow introduced in Proposition \ref{prop: flow}. Then,
\[\eta (0)- \eta^\ell (0) = \sum_{x,y \in \Z^d} \varphi (x,y) \eta (x) = \frac{1}{2} \sum_{x,y \in \Z^d} \varphi (x,y) [\eta (x) - \eta (y)].\]
In the first identity, we used the fact that the flow $\varphi$ connects $\delta_0$ to $p_\ell$; in the second one, we used the anti-symmetry of the flow. Making the transformation $\eta \mapsto \eta^{x,y}$,
\begin{align*}
	&\frac{a}{\sigma_N} \int (\eta (0)- \eta^\ell (0)) f (\eta)  \nu_{\rho}  (d \eta) \\
	&=  \int \frac{a}{2\sigma_N} \sum_{x,y \in \Z^d}  \varphi (x,y) [\eta (x) - \eta (y)] f (\eta)\nu_{\rho}  (d \eta)\\
	&=  \int \frac{a}{4\sigma_N} \sum_{x,y \in \Z^d}  \varphi (x,y) [\eta (x) - \eta (y)] [f (\eta) - f (\eta^{x,y}) ] \nu_{\rho}  (d \eta).
\end{align*}
By Young's inequality and the fact that $E_{\nu_{\rho}} [f] = 1$, the last line is bounded by
\begin{align*}
	&\int  \frac{1}{2}\sum_{x,y \in \Z^d}  p (y-x) \big[ \sqrt{f (\eta)} -\sqrt{ f (\eta^{x,y})} \big]^2  \nu_{\rho}  (d \eta) \\
	&\qquad + \int  \frac{a^2}{8 \sigma_N^2}\sum_{x,y \in \Z^d}  p (y-x)^{-1} \varphi (x,y)^2  \big[ \sqrt{f (\eta)} +\sqrt{ f (\eta^{x,y})} \big]^2  \nu_{\rho}  (d \eta)\\
	&\leq D (\sqrt{f}; \nu_{\rho}) + \frac{C (d,\alpha) a^2}{\sigma_N^2}  \sum_{x,y \in \Z^d} \varphi (x,y)^2 |x-y|^{d+\alpha}.
\end{align*}
We finally conclude the proof by using Proposition \ref{prop: flow}.

\subsection{Proof of Lemma \ref{lemma ineqn 2}}
Since the process is stationary in time, together with  Jensen's inequality, we bound
\[\log \E_\rho \Big[ \exp \Big\{ \frac{a}{\sigma_N} \int_0^{tN} (\eta_s^\ell (0) - \rho) ds \Big\} \Big]  \leq \log E_{\nu_{\rho}}\Big[ \exp \Big\{ \frac{atN}{\sigma_N}  (\eta^\ell (0) - \rho)\Big\} \Big]. \]
Since $\nu_{\rho}$ is a product measure and $\eta(x)$ is bounded, the last line is bounded by
\[\sum_{x \in \Lambda_\ell}  \log E_{\nu_{\rho}}\Big[ \exp \Big\{ \frac{atN}{\sigma_N \ell^d}  (\eta (x) - \rho)\Big\} \Big] \leq \frac{Ca^2t^2N^2}{\sigma_N^2 \ell^d},\]
which concludes the proof.

\subsection{Proof of Proposition \ref{prop: flow}}\label{subsec: flow}

For $\alpha > 2$, one can check directly that the flow constructed by Jara and Menezes \cite{jara2018non} satisfies the estimates in Proposition \ref{prop: flow}. It remains to consider the case $\alpha \leq 2$.  The proof is divided into three cases: $d=1, \alpha = 2$, and $d=2, \alpha =2$, and the remaining cases.

\subsubsection{The case $d=1, \alpha = 2$} The construction of the flow is divided into two steps. We first construct a flow $\varphi_j$ connecting $\delta_{0}$ to $\delta_{j}$ for $1 \leq j \leq \ell$, whose energy has order $j / \log j$. Then, we construct the flow connecting $\delta_{0}$ to $p_\ell$ from those $\varphi_j$'s by linearization.

{\it Step 1.} To construct the flow $\varphi_j$, we first introduce
\[\varphi_j^{0} (x,y) = |y-x|^{-2}  \Big(\sum_{r=1}^j \frac{1}{r} \Big)^{-1} , \quad 0 \leq x < y \leq j,\]
and $\varphi_j^{0} (x,y) = - \varphi_j^{0} (y,x)$ for $0 \leq y < x \leq j$, and $\varphi_j^{0} (x,y)=0$ otherwise. To make $\varphi_j^{0}$ a flow, we need to add some nearest-neighbor corrector. Precisely speaking, for $k=0,1,2,\ldots,j-1$, let $F^0_j (k)$ be the net current of the flow $\varphi_j^{0}$ across  the bound $\{k,k+1\}$,
\[F^0_j (k) = \sum_{x=0}^{k} \sum_{y=k+1}^{j}  \varphi_j^{0} (x,y)= \Big(\sum_{r=1}^j \frac{1}{r} \Big)^{-1}  \sum_{r=1}^{\min \{j-k,k+1\}} \frac{1}{r}.\]
The nearest-neighbor corrector $\varphi_j^{c}$ is defined as
\[\varphi_j^{c} (k,k+1) = 1 - F^0_j (k), \quad k=0,1,2,\ldots,j-1,\]
and $\varphi_j^{c} (k+1,k) = - \varphi_j^{c} (k,k+1)$. Finally, we define $\varphi_j = \varphi_j^{0} + \varphi_j^{c}$.

Now, we claim that $\varphi_j$ is a flow connecting $\delta_{0}$ to $\delta_{j}$.  Indeed,
since the net current of the flow $\varphi_j$ across  the bound $\{k,k+1\}$ is one for $k= 1,2,\ldots,j-1$, we have
\[\sum_{y=0}^{j} \varphi_j (k,y) = 0, \quad k= 1,2,\ldots,j-1,\]
and
\[\sum_{y=1}^{j} \varphi_j (0,y) = 1,\]
thus proving the claim.

Next, we calculate the energy of the flow $\varphi_j$. By Cauchy-Schwarz inequality,
\[\sum_{x,y} \varphi_j (x,y)^2 |y-x|^3 \leq 2 \sum_{x,y} \varphi_j^0 (x,y)^2 |y-x|^3 + 2 \sum_{x,y} \varphi_j^c (x,y)^2 |y-x|^3.\]
By definition, the energy of the flow $\varphi_j^0$ is bounded by
\[\Big(\sum_{r=1}^j \frac{1}{r} \Big)^{-2} \sum_{0 \leq x < y \leq j} |y-x|^{-1} \leq \frac{C j}{(\log j)^2} \sum_{r=1}^j \frac{1}{r} \leq \frac{C j }{\log j}.\]
Since the flow $\varphi_j^{c}$ is supported on nearest-neighbor bonds, its energy is bounded by
\begin{align*}
\sum_{k=0}^{j-1} (1-F^0_j (k))^2 &\leq  \frac{C}{(\log j)^2} \sum_{k=0}^{j-1} \Big(\sum_{r=\min \{j-k+1,k+2\}}^{j} \frac{1}{r}\Big)^2 \\
&\leq  \frac{C}{(\log j)^2} \sum_{k=0}^{\lfloor j/2 \rfloor} \Big(\sum_{r=k}^{j} \frac{1}{r}\Big)^2\\
&\leq  \frac{C}{(\log j)^2} \int_{1}^{j/2} \Big(\log \frac{j}{x} \Big)^2 dx\\
&\leq  \frac{Cj}{(\log j)^2} \int_{2}^{j} \Big(\log u \Big)^2 u^{-2}du\\
&\leq  \frac{Cj}{(\log j)^2}.
\end{align*}
Thus, the energy of the flow $\varphi_j$ has order $j/ \log j$.

{\it Step 2.} Define
\[\varphi = \frac{1}{\ell} \sum_{j=1}^\ell \varphi_j.\]
Then, it is easy to see that $\varphi$ is a flow connecting $\delta_{0}$ to $p_\ell$. Moreover, the energy of $\varphi$ is bounded by
\[\mathcal{E} (\varphi) \leq \frac{1}{\ell} \sum_{j=1}^\ell \mathcal{E} (\varphi_j) \leq \frac{C \ell}{\log \ell},\]
thus concluding the proof.

\subsubsection{The case $d=2, \alpha = 2$} We follow the ideas by Caputo,  Faggionato and Gaudilliere \cite{Caputo2009} based on the Fourier approach. We first calculate, for integers $k,j \geq 1$,
\[\inf_{\varphi} \Big\{\sum_{x,y \in \Lambda_{k,j}} \varphi (x,y)^2 |x-y|^4 \Big\},\]
where $\Lambda_{k,j}:=\{0,1,\ldots,k\} \times \{0,1,\ldots,j\}$, and the infimum is taken over all unit flows from $(0,0)$ to $(k,j)$.
 For integers $k,j \geq 1$, let $\{X^{k,j}_t\}_{t \geq 0}$ be the continuous time random walk on  the box $\Lambda_{k,j}$ starting from $(0,0)$, which jumps from $x \in \Lambda_{k,j}$ to $y \in \Lambda_{k,j}$ at rate $C_0^{-1} |x-y|^{-4}$. Associated with the random walk there is a natural electrical network, and the infimum above is actually  the effective resistance of the electrical network between two points $(0,0)$ and $(k,j)$. The effective resistance of the electrical network between the two points $(0,0)$ and $(k,j)$ also equals the number of visits of the random walk to $(0,0)$ before hitting the point $(k,j)$.  Introduce the truncated kernel
 \[p_{k,j} (x) = p(x) \mathbf{1} \{|x| \leq k \vee j\}, \quad x \in \Z^2.\]
 Then, we can bound the effective resistance of the electrical network between the two points $(0,0)$ and $(k,j)$ by
 \[\sum_{m=0}^\infty p_{k,j}^{(m)} ((0,0)).\]
 Following the proof of (B.6) and (B.7) in  \cite{Caputo2009}, we can show that the last term is bounded by $C \log \log (k \vee j)$.

 Let us define the minimizer of the above infimum by $\varphi_{k,j}$.  Similar to the case $d=1, \alpha=2$, we conclude the proof by taking
 \[\varphi = \frac{1}{\ell^d} \sum_{1 \leq k,j \leq \ell} \varphi_{k,j}.\]

\subsubsection{The remaining cases} The proof is based on a multiscale analysis.

\begin{lemma}\label{lem: flow 1}
	For any positive integer $\ell$, there exists a flow $\varphi$ connecting $p_\ell$ to $p_{2 \ell}$ such that
	\begin{itemize}
		\item[(i)] $\varphi (x,y) = -\varphi (y,x) \neq 0$ if any only if $x \in \Lambda_\ell, y \in \Lambda_{2\ell} \backslash \Lambda_\ell$ or $y \in \Lambda_\ell, x \in \Lambda_{2\ell} \backslash \Lambda_\ell$;
		\item[(ii)] there exists some constant $C = C(d,\alpha)$ such that
		\[\sum_{x,y \in \Z^d} \varphi (x,y)^2 |y-x|^{d+\alpha} \leq C(d,\alpha) \ell^{\alpha-d}.\]
	\end{itemize}
\end{lemma}

\begin{proof}
The idea is to distribute the extra mass at each point in $\Lambda_{\ell}$ uniformly to the points in $\Lambda_{2\ell} \backslash \Lambda_{\ell}$.   Indeed, for $x \in \Lambda_{\ell}, y \in \Lambda_{2\ell} \backslash \Lambda_{\ell},$ define
\[\varphi (x,y) = - \varphi (y,x) = \frac{\ell^{-d} - (2\ell)^{-d}}{(2\ell)^d - \ell^d} = \frac{1}{(2\ell)^d \ell^d}.\]
Then, for any $x \in \Lambda_\ell$,
	\begin{align*}
		\sum_{y \in \Z^d} \varphi (x,y) =   \frac{(2\ell)^{d} - \ell^d}{(2\ell)^d \ell^d} = p_\ell (x) - p_{2\ell} (x),
	\end{align*}
and	for $x \in \Lambda_{2\ell} \backslash \Lambda_{\ell}$, 
	\[\sum_{u \in \Z^d} \varphi (x,u) = = - \sum_{u \in \Lambda_\ell} \varphi (u,x) = - \frac{1}{(2\ell)^d} = p_\ell (x) - p_{2\ell} (x).\]
	Therefore, $\varphi$ is a flow connecting $p_\ell$ to $p_{2 \ell}$.  Moreover, by the construction of $\varphi$, condition (i) is satisfied.
	
	Next, we prove condition (ii). Using the trivial bound
	$|x-y| \leq C \ell$ if $\varphi (x,y) \neq 0$, and noting that $\varphi (x,y)$ has order $\ell^{-2d}$ if it is not zero,
	We bound
	\[\sum_{x,y \in \Z^d} \varphi (x,y)^2 |y-x|^{d+\alpha} \leq C \ell^{2d-4d+d+\alpha} = C \ell^{\alpha-d},\]
	thus concluding the proof.
\end{proof}

For $\ell = 2^K$, define $\ell_k = 2^k$, $0 \leq k \leq K-1$.   Denote by $\varphi_k$ the flow connecting from $p_{\ell_k}$ to $p_{\ell_{k+1}}$ constructed Lemma \ref{lem: flow 1}. Define
\[\varphi = \varphi_{0,1} + \sum_{k=0}^{K-1} \varphi_k,\]
where $\varphi_{0,1}$ is the trivial flow connecting $\delta_0$ to $\delta_1$, that is, $\varphi_{0,1} (0,1) = - \varphi_{0,1} (1,0) = 1$. It is easy to see that $\varphi$ is a flow connecting  $\delta_{0}$ to $p_{\ell}$.  Since $\varphi_{0,1} $ and $\{\varphi_k, 0 \leq k \leq K-1\}$ have different supports,
\begin{align*}
\sum_{x,y \in \Z^d} \varphi (x,y)^2 |y-x|^{d+\alpha} &\lesssim 1 +  \sum_{k=0}^{K-1} \sum_{x,y \in \Z^d} \varphi_k (x,y)^2 |y-x|^{d+\alpha}\\
&\lesssim 1+ \sum_{k=0}^{K-1} 2^{k(\alpha-d)} \\
&\lesssim \begin{cases}
	1 \quad&\text{if} \quad \alpha < d;\\
	\log \ell \quad&\text{if} \quad \alpha = d;\\
	\ell^{\alpha-d} \quad&\text{if} \quad \alpha > d.
\end{cases}
\end{align*}
This concludes the proof for $\ell = 2^K$. 

For general integer $\ell$, let $K$ satisfy $2^K \leq \ell < 2^{K+1}$. Similar to the above argument, it suffices to construct a flow connecting $p_{2^K}$ to $p_\ell$. To this end, define the flow $\varphi$ as
\[\varphi (x,y) = - \varphi (y,x) = \frac{2^{-Kd} - \ell^{-d}}{\ell^d - 2^{Kd}} = \frac{1}{2^{Kd} \ell^d}\]
for $x \in \Lambda_{2^K}, y \in \Lambda_{\ell} \backslash \Lambda_{2^K}$, and $= 0$ otherwise. Its energy is bounded by $C \ell^{\alpha-d}$. This concludes the proof.

\section{Exponential tightness}\label{sec exponential tightness}  In this section, we prove the exponential tightness of the sequence $\{\Gamma^N\}_{N \geq 1}$ in the space $\mathcal{C}([0,T])$ equipped with the uniform topology. Precisely speaking, for any $M > 0$, there exists a compact set $K = K (M) \subset \mathcal{C}([0,T])$ such that
\[\limsup_{N \rightarrow \infty} \frac{1}{a_N^2}\log \mathbb{P}_\rho (\Gamma^N \in K) \leq -  M.\]
It suffices to verify the following two conditions:
\begin{itemize}
	\item[(i)]
	\[\lim_{M \rightarrow \infty}\; \limsup_{N \rightarrow \infty}\; \frac{1}{a_N^2} \log \Pbb_\rho \Big( \sup_{0 \leq t \leq T} |\Gamma^N (t)| >  M \Big) = - \infty;\]
	\item[(ii)]  for any $\varepsilon > 0$,
	\[\lim_{\delta \rightarrow 0}\; \limsup_{N \rightarrow \infty}\; \frac{1}{a_N^2} \log \Pbb_\rho \Big( \sup_{ |t-s| \leq \delta \atop 0 \leq s,t \leq T} |\Gamma^N (t) - \Gamma^N (s)| > \varepsilon \Big) = - \infty.\]
\end{itemize}

In order the deal with supremum over time inside the probability, we first recall the following Garsia-Rodemich-Rumsey inequality (see \cite[page 182]{klscaling} for example).

\begin{proposition}\label{prop GRR ineqn}
	Let $\Gamma \in \mathcal{C} ([0,T])$ and let $\psi(u), \varphi (u)$ be strictly increasing functions such that
	\[\psi (0) = \varphi (0) = 0, \quad \lim_{u \rightarrow \infty} \psi (u) = \infty.\]
	Then, for any $\delta > 0$,
	\[\sup_{ |t-s| \leq \delta \atop 0 \leq s,t \leq T} |\Gamma (t) - \Gamma (s)| \leq 8 \int_0^\delta \psi^{-1} \Big(\frac{4B}{u^2} \Big)\varphi (du),\]
	where
	\[B = \int_0^T ds \,\int_0^T dt\, \psi \Big( \frac{|\Gamma (t) - \Gamma (s)|}{\varphi (|t-s|)}\Big).\]
\end{proposition}

Below, we only prove condition (ii) since condition (i) can be proved in the same way. In the last proposition, take
\[\psi (u) = u^8,\; \varphi (u) = u^{1/3}. \]
Then,
\[\sup_{ |t-s| \leq \delta \atop 0 \leq s,t \leq T} |\Gamma (tN) - \Gamma (sN)| \leq 8 \int_0^\delta \Big(\frac{4B}{u^2} \Big)^{1/8} \frac{du}{3 u^{2/3}} = C_1  B^{1/8} \delta^{1/12}\]
for some constant $C_1 > 0$, where
\[B = \int_0^T ds \,\int_0^T dt\,  \Big( \frac{|\Gamma (Nt) - \Gamma (Ns)|}{|t-s|^{1/3}}\Big)^8. \]
We remark that the exponent $8$ in the definition of $\psi$ is arbitrary. In fact, we only need it to be larger than $6$. By Markov's exponential inequality, for any $A > 0$, we bound
\begin{align*}
	\frac{1}{a_N^2} &\log \Pbb_\rho \Big( \sup_{ |t-s| \leq \delta \atop 0 \leq s,t \leq T} |\Gamma (tN) - \Gamma (sN)| > a_N \sigma_N \varepsilon \Big)\\
	&\leq 	\frac{1}{a_N^2} \log \Pbb_\rho \Big( C_1 B^{1/8} \delta^{1/12} > a_N \sigma_N \varepsilon \Big)\\
	&\leq - \frac{\varepsilon}{C_1 \delta^{1/12}} + \frac{1}{a_N^2} \log \E_\rho \Big[ \exp \Big\{  \frac{a_N}{\sigma_N} B^{1/8}  \Big\}\Big].
\end{align*}
Since $\delta \rightarrow 0$, it suffices to show that there exists some constant $C$ independent of $N$ such that
\[\limsup_{N \rightarrow \infty} \frac{1}{a_N^2} \log \E_\rho \Big[ \exp \Big\{  \frac{a_N}{\sigma_N} B^{1/8}  \Big\}\Big] \leq C.\]
Let
\[h (x) = \exp \Big\{  (7^8 +x)^{1/8}  \Big\},\quad x \geq 0. \]
One could check directly that the function $h$ is convex in $x \geq 0$ and $h(x) \leq \exp \{ 7 + x^{1/8}\}$, see \cite{zhao2025moderate} for example. By Jensen's inequality,
\begin{align*}
	\log \E_\rho \Big[ \exp \Big\{  \frac{a_N}{\sigma_N} B^{1/8}  \Big\}\Big] &\leq 	 \log \E_\rho \Big[ h \Big(\int_0^T ds \,\int_0^T dt\, \Big[\frac{a_N |\Gamma (Nt) - \Gamma (Ns)|}{\sigma_N |t-s|^{1/3}}\Big]^8\Big)  \Big\}\Big]\\
	&\leq \log \frac{1}{T^2}\int_0^T ds \,\int_0^T dt\, \E_\rho  \Big[ h \Big( T^2 \Big[\frac{a_N |\Gamma (Nt) - \Gamma (Ns)|}{\sigma_N |t-s|^{1/3}}\Big]^8\Big)  \Big\}\Big]\\
	&\leq 7+ \log \frac{1}{T^2}\int_0^T ds \,\int_0^T dt\, \E_\rho  \Big[ \exp \Big\{ \frac{a_N T^{1/4} |\Gamma (Nt) - \Gamma (Ns)|}{\sigma_N |t-s|^{1/3}}  \Big\}\Big].
\end{align*}
Since the process is stationary, together with Proposition \ref{prop dev ineq}, there exists some constant $C = C(T,d,\alpha)$ such that
\[\log \E_\rho  \Big[ \exp \Big\{ \frac{a_N T^{1/4} |\Gamma (Nt) - \Gamma (Ns)|}{\sigma_N |t-s|^{1/3}}  \Big\}\Big] \leq C a_N^2 |t-s|^{1/3}.\]
Thus,
\[ \log \E_\rho \Big[ \exp \Big\{  \frac{a_N}{\sigma_N} B^{1/8}  \Big\}\Big] \leq C (1+a_N^2)\]
for some constant $C = C(T,d,\alpha)$. This concludes the proof since $a_N \gg 1$.

\section{The cases $d = 1, \alpha \leq 1$ and $d \geq 2$}\label{sec fbm case}

In this section, we consider the cases $d = 1, \alpha \leq 1$ and $d \geq 2$, where the limit of the occupation time is given by the Brownian motion. In Subsection \ref{subsec rm long}, we recall some estimates associated with the random walk with long jumps. Upper and lower bounds are proved respectively in Subsections \ref{subsec bm up} and \ref{subsec bm low}. 

\subsection{Random walk with long jumps}\label{subsec rm long} Let $\{X_t\}_{t \geq 0}$ be the continuous time random walk on $\Z^d$ with jump rate $p(\cdot)$. Denote by $p(t,x)$ the transition probability of the random walk starting from the origin,
\[p(t,x) = \Pbb(X_t = x | X_0 =0), \quad x \in \Z^d.\]

For any $\lambda > 0$, define the Green function
\[G(\lambda,x) = \int_0^\infty e^{-\lambda t} p (t,x) dt.\]
Since
\[\partial_t p(t,x) = (\Delta_{\rm D} p) (t,x) := \sum_{y \in \Z^d} p(y-x) [p(t,y) - p(t,x)],\]
we have
\begin{equation}\label{G lambda p1}
	(\lambda - \Delta_{\rm D}) G(\lambda,x) = \delta (x).
\end{equation}
Multiplying $G(\lambda,x)$ on both hand sides of \eqref{G lambda p1}, summing over $x \in \Z^d$ and using the summation by parts formula, we obtain that
\begin{equation}\label{G lambda p2}
	\lambda \|G(\lambda,\cdot)\|_{\ell^2 (\Z^d)}^2 + \frac{1}{2}  \sum_{x,y \in \Z^d} p(y-x) [G(\lambda,y) - G(\lambda,x)]^2 = G(\lambda,0).
\end{equation}

The following two lemmas concern about the asymptotic behavior of $G(\lambda,\cdot)$ as $\lambda \rightarrow 0$.

\begin{lemma}\label{lem: G lambda 1} As $\lambda \rightarrow 0$,
	\begin{enumerate}[(i)]
		\item if $d=1$, then
		\[G(\lambda,0) \lesssim \begin{cases}
			1, \quad &\alpha < 1;\\
			-\log \lambda, \quad &\alpha = 1;\\
			\lambda^{\frac{1}{\alpha}-1}, \quad &1 < \alpha < 2;\\
			\lambda^{-1/2}, \quad &\alpha \geq 2;
		\end{cases}\]
		
		\item if $d=2$, then
		\[G(\lambda,0) \lesssim \begin{cases}
			1, \quad &\alpha < 2;\\
			\log \log (1/\lambda), \quad &\alpha = 2;\\
			-	\log \lambda, \quad &\alpha > 2;
		\end{cases}\]
		
		\item if $d \geq 3$, then
		\[G(\lambda,0) \lesssim  1.\]
	\end{enumerate}
\end{lemma}

\begin{lemma}\label{lem: G lambda 2} As $\lambda \rightarrow 0$,
	\begin{enumerate}[(i)]
		\item  If $d \leq 3$, then
		\[ \|G(\lambda,\cdot)\|_{\ell^2 (\Z^d)}^2 \lesssim \begin{cases}
			1, \quad &\alpha < \frac{d}{2};\\
			- \log \lambda, \quad &\alpha = \frac{d}{2};\\
			\lambda^{\tfrac{d}{\alpha}-2}, \quad &\frac{d}{2} < \alpha < 2;\\
			\lambda^{\tfrac{d}{2}-2} (-\log \lambda)^{-\tfrac{d}{2}}, \quad & \alpha = 2;\\
			\lambda^{\tfrac{d}{2}-2}, \quad & \alpha > 2.
		\end{cases}\]
		\item  If $d = 4$, then
		\[ \|G(\lambda,\cdot)\|_{\ell^2 (\Z^d)}^2 \lesssim \begin{cases}
			1, \quad &\alpha < 2;\\
			- \log \lambda, \quad &\alpha \geq  2.
		\end{cases}\]
		\item  If $d \geq 5$, then
		\[ \|G(\lambda,\cdot)\|_{\ell^2 (\Z^d)}^2 \lesssim 1.\]
	\end{enumerate}
\end{lemma}

%\begin{lemma}\label{lem: G lambda 3}
%	\begin{enumerate}[(i)]
	%		\item If $d = 1$, then
	%		\[\sup_{x,y \in \Z^d}| G(\lambda,x) - G(\lambda,y)| \lesssim \begin{cases}
		%			1 &\quad \text{if} \quad \alpha < 1;\\
		%			- \log \lambda &\quad \text{if} \quad \alpha = 1;\\
		%			??? &\quad \text{if} \quad \alpha > 1.
		%		\end{cases}\]
	%		\item If $d = 2$, then
	%		\[\sup_{x,y \in \Z^d}| G(\lambda,x) - G(\lambda,y)| \lesssim \begin{cases}
		%			1 &\quad \text{if} \quad \alpha < 2;\\
		%			?? &\quad \text{if} \quad \alpha = 2;\\
		%			- \log \lambda &\quad \text{if} \quad \alpha > 2.
		%		\end{cases}\]
	%		\item If $d \geq 3$, then
	%		\[\sup_{x,y \in \Z^d}| G(\lambda,x) - G(\lambda,y)| \lesssim 1.\]
	%	\end{enumerate}
%\end{lemma}

Before proving the above lemmas, we first recall basics of Fourier transform. 	For any function $F: \Z^d \rightarrow \R$ such that $\sum_{x \in \Z^d} |F(x)| < + \infty$, define the Fourier transform $\widehat{F}$ of $F$ as
\[\widehat{F} (u) = \sum_{x \in \Z^d} F(x) e^{2\pi i u \cdot x}, \quad u \in \mathbb{T}^d.\]
Then, the Fourier inverse formula reads
\begin{equation}\label{inverse fourier}
	F(x) = \int_{\mathbb{T}^d} \widehat{F} (u) e^{-2\pi i u \cdot x} du.
\end{equation}
The Parseval's identity also holds:
\begin{equation}\label{parseval identity}
	\sum_{x \in \Z^d} F(x)^2 = \int_{\mathbb{T}^d} |\widehat{F} (u)|^2 du.
\end{equation}

With the above notation,
\begin{equation}\label{p hat}
	\widehat{p} (u) = \sum_{x \in \Z^d} p(x) e^{2 \pi i u \cdot x}, \quad  u \in \mathbb{T}^d.
\end{equation}
The following asymptotic results for $	\widehat{p} (u)$, as $u \rightarrow 0$, were proved by Bernardin, Gon{\c c}alves and Sethuraman in \cite{bernardin2016occupation}.

\begin{lemma}[{\cite[Lemma 3.5]{bernardin2016occupation}}]\label{lem p hat}
	As $u \rightarrow 0$,
	\[1 - \widehat{p} (u) =  F_\alpha (u) \big[J(d,\alpha) + o(1)\big],\]
	where
	\[F_\alpha (u) = \begin{cases}
		|u|^\alpha \quad &\text{if} \quad \alpha < 2;\\
		|u|^2 \log |u|\quad &\text{if} \quad \alpha = 2;\\
		|u|^2 \quad &\text{if} \quad \alpha > 2;
	\end{cases}\]
	and
	\[J(d,\alpha) = 2 C_0^{-1} \begin{cases}
		\int_{\mathbb{R}^d} \frac{\sin^2 (\pi q_1)}{|q|^{d+\alpha}} dq \quad &\text{if} \quad \alpha < 2;\\
		- \frac{\pi^2}{d}\quad &\text{if} \quad \alpha = 2;\\
		\frac{\pi^2}{d(\alpha-2)} \quad &\text{if} \quad \alpha > 2.
	\end{cases} \]
\end{lemma}

Now, we are ready to prove Lemmas \ref{lem: G lambda 1} and \ref{lem: G lambda 2}.

\begin{proof}[Proof of Lemma \ref{lem: G lambda 1}] For any $u \in \mathbb{T}^d$, the Fourier transform of $G(\lambda,\cdot)$ is
	\begin{equation}\label{G fourier}
		\widehat{G} (\lambda,u) = \int_0^\infty e^{-\lambda t} \widehat{p} (t,u) dt =  \int_0^\infty e^{-\lambda t} e^{-t (1-\widehat{p} (u))} dt  = \frac{1}{\lambda + 1 - \widehat{p} (u)},
	\end{equation}
	where $\widehat{p}$ is given by \eqref{p hat}. From the Fourier inverse formula \eqref{inverse fourier},
	\[G (\lambda,0) = \int_{\mathbb{T}^d} \frac{1}{\lambda + 1 - \widehat{p} (u)} du.\]
	
	Below, we only consider the case $d=1, \alpha < 2$, and the remaining cases can be proved in the same way. Since $\widehat{p} (u) = \widehat{p} (1-u)$ for $u \in [0,1]$,  together with Lemma \ref{lem p hat},
	\begin{align*}
		G (\lambda,0) &= \Big(\int_0^{1/2} + \int_{1/2}^{1} \Big) du \frac{1}{\lambda + 1 - \widehat{p} (u)} \\
		&= 2 \int_0^{1/2} \frac{1}{\lambda + 1 - \widehat{p} (u)} du\\
		&= 2 \int_0^{1/2} \frac{1}{\lambda + u^\alpha (J(1,\alpha) + e (u))} du,
	\end{align*}
	where $e(u) \rightarrow 0$ as $u \rightarrow 0$. Making the change of variables $u \mapsto \lambda^{1/\alpha} v$,
	\begin{align*}
		G (\lambda,0) &= 2 \lambda^{1/\alpha-1}\int_0^{1/(2\lambda^{1/\alpha})}  \frac{1}{1+v^\alpha (J(1,\alpha) + e(\lambda^{1/\alpha} v))} dv\\
		& \lesssim \begin{cases}
			1, \quad &\alpha < 1;\\
			-\log \lambda, \quad &\alpha = 1;\\
			\lambda^{\frac{1}{\alpha}-1}, \quad &1 < \alpha < 2
		\end{cases}
	\end{align*}
	as $\lambda \rightarrow 0$. This concludes the proof.
\end{proof}

\begin{proof}[Proof of Lemma \ref{lem: G lambda 2}]
	From Parseval's identity \eqref{parseval identity} and the Fourier transform of $G(\lambda,\cdot)$ given in \eqref{G fourier},
	\[\|G(\lambda,\cdot)\|_{\ell^2 (\Z^d)}^2 = \int_{\mathbb{T}^d} |\widehat{G} (\lambda,u)|^2 du = \int_{\mathbb{T}^d} \frac{1}{|\lambda + 1 - \widehat{p} (u)|^2} du.\]
	Below, we only consider the case $d=1, \alpha < 2$, and the remaining cases can calculated in the same way. As in the proof of Lemma \ref{lem: G lambda 1}, using the fact that $\widehat{p} (u) = \widehat{p} (1-u)$ for $u \in [0,1]$ and Lemma \ref{lem p hat}, then making the change of variables $u \mapsto \lambda^{1/\alpha} v$, we have
	\begin{align*}
		\|G(\lambda,\cdot)\|_{\ell^2 (\Z)}^2 &= 2 \lambda^{1/\alpha-2}\int_0^{1/(2\lambda^{1/\alpha})}  \frac{1}{|1+v^\alpha (J(1,\alpha) + e(\lambda^{1/\alpha} v))|^2} dv\\
		& \lesssim \begin{cases}
			1, \quad &\alpha < 1/2;\\
			-\log \lambda, \quad &\alpha = 1/2;\\
			\lambda^{\frac{1}{\alpha}-2}, \quad &1/2 < \alpha < 2
		\end{cases}
	\end{align*}
	as $\lambda \rightarrow 0$, thus concluding the proof.
\end{proof}

\subsection{Upper bound}\label{subsec bm up} For any configuration $\eta \in \Omega$, define
\[G_N ( \eta) = \sum_{x \in \Z^d} G(\tfrac{1}{N},x) [\eta (x)-\rho].\]
Take $\theta \in \mathcal{C}^1 ([0,T])$ and denote $\theta_N (t) = \theta (t/N)$.  By Feynman-Kac formula,
\begin{align*}
	\mathfrak{M}_N (t) &= \exp \Big\{ \frac{ a_N}{\sigma_N} G_N (\eta_{Nt})\theta _N(Nt) \\
	& -\int_0^{tN} \exp \big\{ - \tfrac{ a_N}{\sigma_N} G_N (\eta_s) \theta_N (s) \big\} (\partial_s + L)  \exp \big\{  \tfrac{a_N}{\sigma_N} G_N (\eta_s) \theta_N (s) \big\} ds \Big\}
\end{align*}
is a mean-one exponential martingale with respect to the natural filtration generated by the process. By direct calculations,
\[\exp \big\{ - \tfrac{ a_N}{\sigma_N} G_N (\eta) \theta_N (s) \big\} \partial_s  \exp \big\{  \tfrac{a_N}{\sigma_N} G_N (\eta) \theta_N (s) \big\} = \frac{a_N}{\sigma_N} G_N (\eta) \theta_N^\prime (s),\]
and
\begin{align}
	\exp &\big\{ - \tfrac{ a_N}{\sigma_N} G_N (\eta) \theta_N (s) \big\} L  \exp \big\{  \tfrac{a_N}{\sigma_N} G_N (\eta) \theta_N (s) \big\} \notag\\
	&= \sum_{x,y \in \Z^d} p(y-x) \Big\{ \exp \big\{ \tfrac{a_N}{\sigma_N} \big(G(\tfrac{1}{N},x) - G(\tfrac{1}{N},y)\big) (\eta(y)-\eta(x)) \theta_N (s)\big\} - 1 \Big\}.\label{cal 1}
\end{align}
Since $a_N \ll N/\sigma_N$, by Lemma \ref{lem: G lambda 1} and Proposition \ref{prop sigma N},
\begin{equation}\label{Gx Gy}
 \sup_{x,y \in \Z^d} \Big|\frac{a_N}{\sigma_N} (G(\tfrac{1}{N},x) - G(\tfrac{1}{N},y))\Big| \lesssim \frac{a_N}{\sigma_N} G(\tfrac{1}{N},0) \ll 1,
\end{equation}
unless $d=1,\alpha =2$, in which case we have
\[\sup_{x,y \in \Z^d} \Big|\frac{a_N}{\sigma_N} (G(\tfrac{1}{N},x) - G(\tfrac{1}{N},y))\Big| \lesssim \frac{a_N}{\sigma_N} G(\tfrac{1}{N},0) \ll \sqrt{\log N}.\]
However, since we are concentrating on the cases $d = 1, \alpha \leq 1$ and $d \geq 2$, the above bound is sufficient for our purpose. To be precise, using the basic inequality $|e^x -1 -x - x^2/2|\leq C |x|^3$ if $|x| \ll 1$,
together with Taylor's expansion up to the second order, for $N$ large enough, \eqref{cal 1} equals
\begin{align}
	&\frac{a_N \theta_N (s)}{\sigma_N} \sum_{x,y \in \Z^d} p(y-x) \big(G(\tfrac{1}{N},x) - G(\tfrac{1}{N},y)\big) (\eta(y)-\eta(x))\label{eqn 1}\\
	&+ \frac{a_N^2 \theta_N (s)^2}{2\sigma_N^2} \sum_{x,y \in \Z^d} p(y-x) \big(G(\tfrac{1}{N},x) - G(\tfrac{1}{N},y)\big)^2 (\eta(y)-\eta(x))^2\label{eqn 2}\\
	&+ \mathcal{O} \Big(\frac{ a_N^3}{\sigma_N^3} \sum_{x,y \in \Z^d} p(y-x)  |G(\tfrac{1}{N},x) - G(\tfrac{1}{N},y)|^3\Big).\label{eqn 3}
\end{align}
Since $N \sum_{x,y \in \Z^d} p (y-x) |G(\tfrac{1}{N},x) - G(\tfrac{1}{N},y)|^2$ has order $\sigma_N^2$, together with \eqref{Gx Gy},
\begin{align*}
	\eqref{eqn 3} \lesssim \frac{a_N^3}{N\sigma_N}  \sup_{x,y \in \Z^d} \Big| G(\tfrac{1}{N},x) - G(\tfrac{1}{N},y)\Big| \ll \frac{a_N^2}{N},
\end{align*}
which converges to zero as $N \rightarrow \infty$ since $a_N \ll N / \sigma_N$. Using the summation by parts formula and \eqref{G lambda p1}, we can write \eqref{eqn 1} as
\[ \frac{a_N \theta_N (s)}{N \sigma_N} G_N (\eta) - \frac{a_N \theta_N (s)}{\sigma_N} \eta (0).\]
Therefore,
\begin{equation}\label{eqn m_N}
	\begin{aligned}
		&\mathfrak{M}_N (t) := \exp \Big\{ a_N^2 \Big[ \mathfrak{Q}_N (t)
		+ \frac{1}{a_N \sigma_N} \int_0^{tN}  \theta_N (s) \eta_s (0) ds \\
		&- \frac{1}{2\sigma_N^2} \int_0^{tN}  \sum_{x,y \in \Z^d} p(y-x) \big(G(\tfrac{1}{N},x) - G(\tfrac{1}{N},y)\big)^2 (\eta_s(y)-\eta_s(x))^2 \theta_N (s)^2 ds
		+ o_N (1) \Big] \Big\},
	\end{aligned}
\end{equation}
where $o_N (1) \rightarrow 0$ as $N \rightarrow \infty$, and
\begin{equation}\label{eqn Q_N}
	\mathfrak{Q}_N (t) = \frac{1}{a_N \sigma_N} G_N (\eta_{Nt}) \theta_N (Nt) - \frac{1}{N a_N \sigma_N} \int_0^{tN} G_N (\eta_{s}) \theta_N (s) ds.
\end{equation}

The next lemma implies that $\mathfrak{Q}_N$ does not contribute to the moderate deviation rate functional of the occupation time.

\begin{lemma}\label{lem: Q vanish}
	For any $0 \leq t \leq T$,
	\[\lim_{N \rightarrow \infty} \frac{1}{a_N^2}\log \E_\rho \big[\exp \{a_N^2 \mathfrak{Q}_N (t)\}\big] = 0.\]
\end{lemma}

\begin{proof}
	By H{\"o}lder's inequality, we only need to deal with the two terms on the right hand side of \eqref{eqn Q_N} respectively. For the first term on the right hand side of \eqref{eqn Q_N}, since the process is stationary and $\nu_{\rho}$ is a product measure,
	\begin{align*}
		&\lim_{N \rightarrow \infty} \frac{1}{a_N^2}\log \E_\rho \Big[ \exp \Big\{ \frac{\theta (t)a_N }{\sigma_N} G_N (\eta_{Nt}) \theta (t)\Big\}\Big] \\
		=& 	\lim_{N \rightarrow \infty} \frac{1}{a_N^2} \sum_{x \in \Z^d} \log E_{\nu_{\rho}} \Big[ \exp \Big\{ \frac{\theta_N (Nt)a_N}{\sigma_N} G(\tfrac{1}{N},x) (\eta(x) - \rho)\Big\}\Big]\\
		\leq& \lim_{N \rightarrow \infty} \frac{C(\rho) \theta(t)^2}{\sigma_N^2} \sum_{x \in \Z^d} G(\tfrac{1}{N},x)^2 = 0,
	\end{align*}
	where we used Lemma \ref{lem: G lambda 2} in the last identity.  For the second term on the right hand side of \eqref{eqn Q_N}, by Jensen's inequality and the last equation,
	\begin{align*}
		&\lim_{N \rightarrow \infty} \frac{1}{a_N^2}\log \E_\rho \Big[ \exp \Big\{ \frac{ a_N }{N \sigma_N} \int_0^{tN}  G_N (\eta_s)\theta_N (s)ds\Big\}\Big] \\
		\leq& 	\lim_{N \rightarrow \infty} \frac{1}{tN}\int_0^{tN}  \frac{1}{a_N^2}  \log E_{\nu_{\rho}} \Big[ \exp \Big\{ \frac{ t \theta_N(s) a_N}{\sigma_N}  G_N (\eta)\Big\}\Big] ds = 0,
	\end{align*}
	thus concluding the proof.
\end{proof}

The next lemma deals with the third term inside the exponential in \eqref{eqn m_N}.

\begin{lemma}\label{lem 4.5} For any $0 \leq t \leq T$,
	\begin{multline}\label{B limit 1}
		\lim_{N \rightarrow \infty} \frac{1}{a_N^2} \log \E_\rho \Big[ \exp \Big\{ \int_0^{tN} \frac{ a_N^2}{2 \sigma_N^2}\sum_{x,y \in \Z^d} p(y-x) (G(\tfrac{1}{N},x) - G(\tfrac{1}{N},y))^2 \\
		\times \big[(\eta_s(y)-\eta_s(x))^2 - 2 \chi (\rho) \big] \theta_N (s)^2 ds\Big\}\Big]
		= 0.
	\end{multline}
\end{lemma}

\begin{proof}
	Define
	\[w^N_{x,y} = p(y-x) (G(\tfrac{1}{N},x) - G(\tfrac{1}{N},y))^2, \quad Z_N = \sum_{x,y \in \Z^d} p(y-x) (G(\tfrac{1}{N},x) - G(\tfrac{1}{N},y))^2.\]
	By Jensen's inequality, the limit in \eqref{B limit 1} is bounded by
	\[	\lim_{N \rightarrow \infty} \frac{1}{a_N^2 Z_N} \sum_{x,y \in \Z^d} w_{x,y}^N \log \E_\rho \Big[ \exp \Big\{ \int_0^{tN} \frac{ a_N^2Z_N}{2 \sigma_N^2} [(\eta_s(y)-\eta_s(x))^2 - 2 \chi (\rho) ] \theta_N (s)^2ds\Big\}\Big].\]
	By Proposition \ref{prop dev ineq}, the above logarithm is bound by $C a_N^4 Z_N^2 / \sigma_N^2$ for some constant $C=C(T,d,\alpha)$. Since $Z_N  \lesssim \sigma_N^2/N$, the last expression is bounded by $C a_N^2 \sigma_N^2/N^2$. Since $a_N \ll N/\sigma_N$, the proof is concluded.
\end{proof}

Note that
\begin{equation}\label{limit 1}
\lim_{N \rightarrow \infty} \frac{2 \chi (\rho)  N}{\sigma_N^2} \sum_{x,y \in \Z^d} p(y-x) \big(G(\tfrac{1}{N},x) - G(\tfrac{1}{N},y)\big)^2 = 1.
\end{equation}
Thus, we have shown that
\begin{equation}\label{exp martingale}
	\begin{aligned}
		\mathfrak{M}_N (t) &= \exp \Big\{ a_N^2  \Big[
		\frac{1}{a_N \sigma_N} \int_0^{tN}  \theta_N (s) \eta_s (0) ds - \frac{1}{2N} \int_0^{tN}   \theta_N (s)^2 ds
		+ R^N_t \Big] \Big\}\\
		&= \exp \Big\{ a_N^2 \Big[
		\int_0^{t}  \theta (s) (\Gamma^N)^\prime (s)ds - \frac{1}{2} \int_0^{t}   \theta(s)^2 ds
		+ R^N_t \Big] \Big\}\\
		&= \exp \Big\{ a_N^2 \Big[ \theta (t) \Gamma^N (t) -
		\int_0^{t}  \theta^\prime (s) \Gamma^N (s)ds - \frac{1}{2} \int_0^{t}   \theta(s)^2 ds
		+ R^N_t \Big] \Big\}.
	\end{aligned}
\end{equation}
In the last identity, we used the integration by parts formula and the fact that $\Gamma^N (0) = 0$. The error $R^N_t$ satisfies that  for any $0 \leq t \leq T$ and for any $M > 0$,
\begin{equation}\label{eqn RNt}
	\lim_{N \rightarrow \infty} \frac{1}{a_N^2} \log \E_\rho \big[\exp \{a_N^2 M R^N_t \}\big] = 0.
\end{equation}

Recall that in Section \ref{sec exponential tightness}, we have proven that the sequence $\{\Gamma^N\}_{N \geq 1}$ is exponentially tight in $\mathcal{C} ([0,T])$. Thus, to conclude the proof, it suffices to prove the upper bound over compact sets in $\mathcal{C} ([0,T])$. Let $\mathcal{K} \subset \mathcal{C} ([0,T])$ be any compact subset.  For any $\delta > 0$, denote
\[A_{N,\delta} = \{|R^N_T| \leq \delta\}.\]
By \eqref{eqn RNt} and exponential Markov's inequality,
\[\lim_{N \rightarrow \infty} \frac{1}{a_N^2} \log \Pbb_\rho \big[A_{N,\delta}^c \big] = - \infty.\]
Thus,
\begin{align*}
	\limsup_{N \rightarrow \infty} &\frac{1}{a_N^2}\log \Pbb_\rho \Big(\Gamma^N \in \mathcal{K} \Big) \\
	&= \limsup_{N \rightarrow \infty} \frac{1}{a_N^2}\log \Pbb_\rho \Big( \{\Gamma^N \in \mathcal{K} \} \cap A_{N,\delta}\Big).
\end{align*}
By \eqref{exp martingale}, on the event $\big\{ \Gamma^N \in \mathcal{K}\big\} \bigcap A_{N,\delta}$,
\[\mathfrak{M}_N (T)^{-1} \leq \sup_{\gamma \in \mathcal{K}} \exp \Big\{  a_N^2  \Big[ - \theta (T) \gamma (T) +  \int_0^T \theta^\prime (s) \gamma (s) ds + \frac{1}{2} \int_0^T \theta (s)^2 ds + \delta \Big] \Big\}.\]
Therefore,
\begin{align*}
	\limsup_{N \rightarrow \infty} &\frac{1}{a_N^2}\log \Pbb_\rho \Big(\Gamma^N \in \mathcal{K} \Big) \\
	&= 	\limsup_{N \rightarrow \infty} \frac{1}{a_N^2}\log \E_\rho \Big[ \mathfrak{M}_N (T)^{-1} \mathfrak{M}_N (T) \mathbf{1}_{\{\Gamma^N \in \mathcal{K}\} \cap A_{N,\delta} }\Big]\\
	&\leq - \inf_{\gamma \in \mathcal{K}} \Big\{ \theta (T) \gamma (T) - \int_0^T \theta^\prime (s) \gamma (s) ds - \frac{1}{2} \int_0^T \theta (s)^2 ds \Big\} + \delta.
\end{align*}
Letting $\delta \rightarrow 0$ first and then optimizing over $\theta$, we obtain that
\begin{align*}
	\limsup_{N \rightarrow \infty} &\frac{1}{a_N^2}\log \Pbb_\rho \Big(\Gamma^N \in \mathcal{K} \Big) \\
	&\leq - \sup_{\theta \in \mathcal{C}^1 ([0,T])} \inf_{\gamma \in \mathcal{K}} \Big\{\theta (T) \gamma (T) - \int_0^T \theta^\prime (s) \gamma (s) ds - \frac{1}{2} \int_0^T \theta (s)^2 ds \Big\}.
\end{align*}
By the minimax lemma (see \cite{gao2003moderate} for example), we can exchange the order of the above supremum and minimum.   It is easy to see that
\[\sup_{\theta \in \mathcal{C}^1 ([0,T])} \Big\{\theta (T) \gamma (T) - \int_0^T \theta^\prime (s) \gamma (s) ds - \frac{1}{2} \int_0^T \theta (s)^2 ds \Big\} = \mathcal{I}_{d,\alpha} (\gamma).\]
This finishes the proof.

\subsection{Lower bound}\label{subsec bm low}
For any function $\theta \in \mathcal{C} ([0,T])$, define the measure $\Pbb^N_{\theta,\rho}$ on the space $\mathcal{D} ([0,\infty), \Omega)$ as
\begin{equation}\label{P theta}
\frac{d \Pbb^N_{\theta,\rho}}{d \Pbb_{\rho}} \Big|_{\mathcal{F}^N_t} = \mathfrak{M}_N (t)
\end{equation}
where $\mathcal{F}^N_t$ is the $\sigma$-algebra generated by $\{\eta_{Ns}, 0 \leq s \leq t\}$. Under $\Pbb^N_{\theta,\rho}$, $\{\eta_t, t \geq 0\}$ is a time-inhomogeneous Markov process with infinitesimal generator $L_{N,t}^\theta$ acting on local functions $f: \Omega \rightarrow \R$ as
\begin{multline*}
	L_{N,t}^\theta f (\eta) = \frac{1}{2} \sum_{x,y \in \Z^d} p(y-x) \exp \Big\{  \frac{a_N}{\sigma_N} \big(G(\tfrac{1}{N},y) - G(\tfrac{1}{N},x) \big) (\eta (x) - \eta(y)) \theta (\tfrac{t}{N}) \Big\} \\
	\times \Big(f(\eta^{x,y}) - f(\eta)\Big).
\end{multline*}

We first state a lemma which will be used several times along the proof.

\begin{lemma}\label{lem measure change}
Let $A \subset \mathcal{D} ([0,\infty), \Omega)$. If
\[\lim_{N \rightarrow \infty}\frac{1}{a_N^2} \log \Pbb_\rho (A) = -\infty,\]
then
\[\lim_{N \rightarrow \infty}\frac{1}{a_N^2} \log \Pbb^N_{\theta,\rho} (A) = -\infty.\]
In particular, the indicator function $\mathbf{1}_A$ converges in $\Pbb^N_{\theta,\rho}$-probability to zero as $N \rightarrow \infty$.
\end{lemma}

\begin{proof}
Without loss of generality, assume that the event $A$ is $\mathcal{F}^N_T$-measurable.	By \eqref{eqn m_N},
	\[\mathfrak{M}_N (T; \theta)^2 \leq C e^{C a_N^2} \mathfrak{M}_N (T; 2\theta)\]
	for some constant $C = C(\theta,T) > 0$.  Then, by Cauchy-Schwarz inequality,
	\begin{align*}
		\log \Pbb^N_{\theta,\rho} (A)  &= \log \E_{\rho} \Big[\mathfrak{M}_N (T; \theta) \mathbf{1}_A\Big]\\
		&\leq \frac{1}{2}\log \E_{\rho} \Big[\mathfrak{M}_N (T; \theta)^2 \Big] + \frac{1}{2}\log \Pbb_{\rho} (A)\\
		&\leq \frac{1}{2}\log C + \frac{1}{2}Ca_N^2 + \frac{1}{2}\log \Pbb_{\rho} (A).
	\end{align*}
	This suffices to conclude the proof since $a_N \gg 1$.
\end{proof}

The following result concerns about the law of large numbers for the occupation time $\Gamma^N(t)$ with respect to the measure $\Pbb^N_{\theta,\rho}$.

\begin{lemma}\label{lem lln}
The occupation time $\{\Gamma^N (t), 0 \leq t \leq T\}$ converges in  $\Pbb^N_{\theta,\rho}$-probability, as $N \rightarrow \infty$, in the space $\mathcal{C} ([0,T])$  to the deterministic process $\{\Theta (t), 0 \leq t \leq T\}$, where
\[\Theta (t) = \int_0^t \theta (s) ds, \quad 0 \leq t \leq T.\]
\end{lemma}

\begin{proof}
By Dynkin's martingale formula,
\[M_N (t) = \frac{1}{a_N \sigma_N} G_N (\eta_{Nt}) - \frac{1}{a_N \sigma_N} G_N (\eta_{0}) - \frac{1}{a_N \sigma_N} \int_0^{tN} L_{N,s}^\theta  G_N (\eta_{s}) ds \]
is a $\Pbb^N_{\theta,\rho}$-martingale with respect to the filtration $\mathcal{F}^N_t$. Moreover, the quadratic variation of $M_N (t)$ is given by
\begin{align*}
	\langle M_N \rangle_t &= \frac{1}{a_N^2 \sigma_N^2} \int_0^{tN} \big\{ L_{N,s}^\theta  [G_N (\eta_{s})^2 ] - 2 G_N (\eta_s ) L_{N,s}^\theta G_N (\eta_s) \big\} ds \\
	&= \frac{1}{2a_N^2 \sigma_N^2} \int_0^{tN} \sum_{x,y \in \Z^d}  \exp \Big\{  \frac{a_N}{\sigma_N} \big(G(\tfrac{1}{N},y) - G(\tfrac{1}{N},x) \big)
 (\eta (x) - \eta(y)) \theta (\tfrac{s}{N}) \Big\} 	\\
 & \qquad \times p(y-x) (\eta_s (x) - \eta_s (y))^2 \big(G(\tfrac{1}{N},x) - G(\tfrac{1}{N},y)\big)^2 ds.
\end{align*}
By \eqref{Gx Gy},
\[	\langle M_N \rangle_T \lesssim \frac{N}{a_N^2 \sigma_N^2} \sum_{x,y \in \Z^d} p(y-x) \big(G(\tfrac{1}{N},x) - G(\tfrac{1}{N},y)\big)^2 .\]
Together with \eqref{limit 1} and Doob's inequality,
\begin{equation}\label{key}
	\lim_{N \rightarrow \infty} \E^N_{\theta,\rho} \Big[\sup_{0 \leq t \leq T} M_N (t)^2\Big] = 0.
\end{equation}

Now, we calculate the integral term in the definition of $M_N$. By direct calculations, \eqref{Gx Gy},  and Taylor's expansion up to the first order,
\begin{align*}
	 L_{N,s}^\theta  G_N (\eta) &= \frac{1}{2} \sum_{x,y \in \Z^d}  \exp \Big\{  \frac{a_N}{\sigma_N} \big(G(\tfrac{1}{N},y) - G(\tfrac{1}{N},x) \big)
	 (\eta (x) - \eta(y)) \theta (\tfrac{s}{N}) \Big\} \\
	 &\qquad \times p(y-x) (\eta (x) - \eta (y)) \big(G(\tfrac{1}{N},y) - G(\tfrac{1}{N},x)\big)\\
	 &= \frac{1}{2} \sum_{x,y \in \Z^d}  p(y-x) (\eta (x) - \eta (y)) \big(G(\tfrac{1}{N},y) - G(\tfrac{1}{N},x)\big) \\
	 &\qquad + \frac{a_N}{2\sigma_N} \sum_{x,y \in \Z^d}  p(y-x) (\eta (x) - \eta (y))^2 \big(G(\tfrac{1}{N},y) - G(\tfrac{1}{N},x)\big)^2 \theta(\tfrac{s}{N}) + \varepsilon_{N,1} (G),
\end{align*}
where
\[|\varepsilon_{N,1} (G)| \lesssim \frac{a_N^2}{\sigma_N^2} \sum_{x,y} p(y-x) \big|G(\tfrac{1}{N},y) - G(\tfrac{1}{N},x)\big|^3. \]
By the summation by parts formula and \eqref{G lambda p1}, the first term on the right hand side of $ L_{N,s}^\theta  G_N (\eta)$ equals
\begin{align*}
	\sum_{x \in \Z^d} \bar{\eta} (x) \Delta_D G (\tfrac{1}{N},x) = \frac{1}{N} G_N (\eta) - \bar{\eta} (0).
\end{align*}
Thus,
\begin{equation}\label{M N t}
\begin{aligned}
	M_N (t) &= Q_N (t) + \Gamma^N (t) \\
	&- \frac{1}{2 \sigma_N^2} \int_0^{tN} \sum_{x,y}  p(y-x) (\eta_s (x) - \eta_s (y))^2 \big(G(\tfrac{1}{N},y) - G(\tfrac{1}{N},x)\big)^2 \theta(\tfrac{s}{N}) ds + \varepsilon_{N,2} (G),
\end{aligned}
\end{equation}
where
\[Q_N (t) = \frac{1}{a_N \sigma_N} G_N (\eta_{Nt}) - \frac{1}{a_N \sigma_N} G_N (\eta_{0}) - \frac{1}{Na_N\sigma_N} \int_0^{tN} G_N (\eta_s) ds,\]
and
\[|\varepsilon_{N,2} (G)| \lesssim \frac{N a_N}{\sigma_N^3} \sum_{x,y} p(y-x) \big|G(\tfrac{1}{N},y) - G(\tfrac{1}{N},x)\big|^3.\]
By \eqref{Gx Gy} and \eqref{limit 1},
\[\lim_{N \rightarrow \infty} \varepsilon_{N,2} (G)= 0.\]
By Lemmas \ref{lem: Q vanish} and \ref{lem measure change}, $Q_N (t)$ converges to zero in $\mathbb{P}^N_{\theta,\rho}$-probability as $N \rightarrow \infty$. By Lemmas \ref{lem 4.5} and \ref{lem measure change}, we can replace the integral term on the right hand side of \eqref{M N t} by
\[\frac{\chi (\rho)}{ \sigma_N^2} \int_0^{tN} \sum_{x,y}  p(y-x) \big(G(\tfrac{1}{N},y) - G(\tfrac{1}{N},x)\big)^2 \theta(\tfrac{s}{N}) ds,\]
with the error term converging in $\Pbb^N_{\theta,\rho}$-probability to zero as $N \rightarrow \infty$.  By \eqref{limit 1}, the last expression converges to $\Theta (t)$ as $N \rightarrow \infty$. Therefore, letting $N \rightarrow \infty$ in \eqref{M N t}, we obtain that
\[\lim_{N \rightarrow \infty} \Gamma^N (t) = \Theta (t) \quad \text{in $\Pbb^N_{\theta,\rho}$-probability}\]
for every $0 \leq t \leq T$.

To show the converge in the space  $\mathcal{C} ([0,T])$, we need to show that the sequence of processes $\{\Gamma^N\}_{N \geq 1}$ is tight in $\mathcal{C} ([0,T])$ with respect to the probability measure $\Pbb^N_{\theta,\rho}$. By \cite{klscaling}, it  suffices to show that
	\[\lim_{M \rightarrow \infty}\; \limsup_{N \rightarrow \infty}\;  \Pbb^N_{\theta,\rho} \Big( \sup_{0 \leq t \leq T} |\Gamma^N (t)| >  M \Big) = 0;\]
	and for any $\varepsilon > 0$,
	\[\lim_{\delta \rightarrow 0}\; \limsup_{N \rightarrow \infty}\;  \Pbb^N_{\theta,\rho} \Big( \sup_{ |t-s| \leq \delta \atop 0 \leq s,t \leq T} |\Gamma^N (t) - \Gamma^N (s)| > \varepsilon \Big) = 0.\]
The above two estimates follow immediately from Subsection \ref{sec exponential tightness} and Lemma \ref{lem measure change}. This completes the proof.
\end{proof}

Now, we are ready to prove the lower bound. We need to show that, for any open set $O \subset \mathcal{C} ([0,T])$,
\begin{equation}\label{lower bound}
	\liminf_{N \rightarrow \infty} \frac{1}{a_N^2} \log \Pbb_\rho \Big(\Gamma^N \in O\Big) \geq - \inf_{\gamma \in O} \mathcal{I}_{d,\alpha} (\gamma).
\end{equation}
If $\inf_{\gamma \in O} \mathcal{I}_{d,\alpha} (\gamma) = +\infty$, then there is nothing to prove. So, we assume that the infimum is finite. Take $\gamma \in O$ such that $\mathcal{I}_{d,\alpha} (\gamma) < +\infty$. We take $\theta (t) = \gamma^\prime (t)$ for $0 \leq t \leq T$ and define $\Pbb^N_{\theta,\rho}$ as in \eqref{P theta}.  Then, by Lemma \ref{lem lln},
\begin{equation}
	\lim_{N \rightarrow \infty} \Gamma^N(t) = \gamma (t) \quad \text{in $\Pbb^N_{\theta,\rho}$-probability}.
\end{equation}
Thus,
\begin{align*}
	\liminf_{N \rightarrow \infty} \frac{1}{a_N^2} \log \Pbb_\rho \Big(\Gamma^N \in O\Big) &= 	\liminf_{N \rightarrow \infty} \frac{1}{a_N^2} \log \E^N_{\theta,\rho} \Big[ \mathfrak{M}_N (T)^{-1} \mathbf{1} \{ \Gamma^N \in O \} \Big]\\
	&= \liminf_{N \rightarrow \infty} \frac{1}{a_N^2} \log \E^N_{\theta,\rho} \Big[ \mathfrak{M}_N  (T)^{-1}   \big|  \Gamma^N \in O  \Big]\\
	& \leq \liminf_{N \rightarrow \infty} \frac{1}{a_N^2}  \E^N_{\theta,\rho} \Big[ \log \mathfrak{M}_N  (T)^{-1}   \big|  \Gamma^N \in O  \Big]\\
	& = \liminf_{N \rightarrow \infty} \frac{1}{a_N^2}  \E^N_{\theta,\rho} \Big[ \log \mathfrak{M}_N  (T)^{-1}    \Big].
\end{align*}
In the last inequality, we used Jensen's inequality. By \eqref{exp martingale} and Lemma \ref{lem measure change}, the last limit equals
\[-\Big( \theta (T) \Theta (T) - \int_0^T \theta^\prime (s) \Theta (s) ds - \frac{1}{2} \int_0^T \theta (s)^2 ds\Big) = -\frac{1}{2} \int_0^T [\gamma^\prime (s)]^2 ds = -\mathcal{I}_{d,\alpha} (\gamma).\]
Therefore, for any $\gamma \in O$ such that $\mathcal{I}_{d,\alpha} (\gamma) < + \infty$,
\[	\liminf_{N \rightarrow \infty} \frac{1}{a_N^2} \log \Pbb_\rho \Big(\Gamma^N \in O\Big) \geq - \mathcal{I}_{d,\alpha} (\gamma).\]
We conclude the proof of \eqref{lower bound} by optimizing over $\gamma \in O$.

\section{The case $d=1, \alpha > 1$}\label{sec bm case}

In Subsection \ref{subsec fluc field}, we state a result for the moderate deviations of the fluctuation field. The super-exponential estimate proved in Subsection \ref{subsec sup exp} allows us to relate the occupation time to the density fluctuation field at the level of moderate deviations. Finite dimensional upper and lower bounds are proved respectively in Subsections \ref{subsec fbm upper} and \ref{subsec fbm low}. Finally, we conclude the proof in Subsection \ref{subsec fbm path}. 

\subsection{Density fluctuation fields}\label{subsec fluc field} Although in this section we focus on the case $d=1, \alpha > 1$, the results in this subsection hold for any dimension $d$ and any $\alpha > 0$. Thus, we state them generally.

The density fluctuation field $\mathcal{Y}^N_t \in \mathcal{S}^\prime (\R^d)$ of the process, acting on $H \in \mathcal{S} (\R^d)$, is defined as
\[\mathcal{Y}^N_t (H) = \frac{1}{\theta_N^{d/2}} \sum_{x \in \Z^d} \bar{\eta}_{sN} (x) H(\tfrac{x}{\theta_N}),\]
where
\begin{equation}
	\theta_N = \begin{cases}
		N^{1/\alpha} \quad &\text{if} \quad \alpha < 2,\\
		(N \log N)^{1/2}  \quad &\text{if} \quad \alpha = 2,\\
		N^{1/2}, \quad &\text{if} \quad \alpha > 2.\\
	\end{cases}
\end{equation}

For $\alpha > 2$, define
\[\sigma^2 (p) = C_0^{-1} \sum_{y \in \Z^d} |y|^{-d-\alpha+2}\]
and for $\alpha =2$, define
\[\sigma^2 (p) = \lim_{N \rightarrow \infty} \frac{1}{C_0 \log N} \sum_{|y| \leq N} |y|^{-d} = \frac{2 \pi^{d/2}}{C_0\Gamma (d/2)}.\]
Define the operator $\mathcal{A}: \mathcal{S} (\R^d) \rightarrow \mathcal{S} (\R^d)$ as
\begin{itemize}
	\item[(i)] for $0 < \alpha < 2$,
	\begin{equation}
		\mathcal{A} f (u) = C_0^{-1} \int_{\mathbb{R}^d}  \frac{H(v) - H(u)}{|v-u|^{d+\alpha}} dv, \quad f \in \mathcal{S} (\R^d) ;
	\end{equation}
\item[(ii)] for $\alpha \geq 2$,
\begin{equation}
	\mathcal{A} f (u) = \frac{\sigma^2 (p)}{d} \Delta f (u), \quad  f \in \mathcal{S} (\R^d).
\end{equation}
\end{itemize}
Note that in the case $0 < \alpha < 2$, the operator $\mathcal{A}$ is a constant multiple of the fractional Laplacian $- (-\Delta)^{\alpha/2}$.

\begin{definition}
	We say that $\mathcal{Y}_\cdot \in \mathcal{D} ([0,T], \mathcal{S}^\prime (\R^d))$ is a stationary solution to the following infinite-dimensional Ornstein–Uhlenbeck equation
	\begin{equation}\label{ou}
		d \mathcal{Y}_t = \mathcal{A} \mathcal{Y}_t \,dt +  \sqrt{- 2\chi (\rho) \mathcal{A}}\, d \mathcal{M}_t,
	\end{equation}
where $\mathcal{M}_t$ is the standard $d$-dimensional Brownian motion, provided that
\begin{itemize}
	\item[(i)] for any $0 \leq t \leq T$, any $H,G \in \mathcal{S}^\prime (\R^d)$,
	\[\E [\mathcal{Y}_t (H) \mathcal{Y}_t (G)] = \chi (\rho) \langle H,G\rangle;\]
	\item[(ii)] for any $H \in \mathcal{S}^\prime (\R^d)$
	\[\mathcal{M}_t (H) := \mathcal{Y}_t (H) - \int_0^t  \mathcal{Y}_s (\mathcal{A}  H)  ds\]
	is a martingale with respect to the natural filtration generated by $\mathcal{Y}_\cdot$ of quadratic variation
	\[\langle \mathcal{M} (H)\rangle_t = 2 \chi (\rho) t \langle (-\mathcal{A})H,H\rangle. \]
\end{itemize}
\end{definition}

The following result was proved by Gon{\c c}alves and Jara \cite{gonccalves2018density} in dimension one for the asymmetric and symmetric exclusion process with long jumps in one dimension, whose proof can be extended to higher dimensions in the symmetric case straightforward.

\begin{proposition}\label{prop: yN clt}
The sequence of processes $\{\mathcal{Y}^N_t, 0 \leq t \leq T\}$ converges, as $N \rightarrow \infty$, in distribution in the space $\mathcal{D} ([0,T], \mathcal{S}^\prime (\R^d))$ to the process $\{\mathcal{Y}_t, 0 \leq t \leq T\}$, the unique stationary solution to the Ornstein–Uhlenbeck equation \eqref{ou}.
\end{proposition}

Below, we fix a real sequence $\{\beta_N\}_{N \geq 1}$ such that
\begin{equation}\label{beta N}
	1 \ll \beta_N \ll \theta_N^{d/2}.
\end{equation}
We will study the moderate deviations for the sequence of processes $\{\mathcal{Y}^N_t / \beta_N, 0 \leq t \leq T\}_{N \geq 1}$ and $\{\mathcal{Y}_t / \beta_N, 0 \leq t \leq T\}_{N \geq 1}$, where the process $\mathcal{Y}_\cdot$ is the unique solution to the Ornstein-Uhlenbeck process \eqref{ou}. Before stating the results, we need to introduce the moderate deviation rate functional. For any $H \in \mathcal{C}_c^\infty ([0,T] \times \R^d)$ and any $\mu \in \mathcal{D} ([0,T], \mathcal{S}^\prime (\R^d))$, define the linear functional
\[\ell_T (\mu,H) := \langle \mu_T,H_T\rangle - \langle \mu_0,H_0\rangle - \int_0^T \langle \mu_s,(\partial_s + \mathcal{A})H_s\rangle.\]
The dynamical rate functional $Q_{\rm dym}$, which acts on  $\mu \in \mathcal{D} ([0,T], \mathcal{S}^\prime (\R^d))$, is defined as
\[Q_{\rm dym} (\mu) := \sup_{H \in \mathcal{C}_c^\infty ([0,T] \times \R^d)} \Big\{ \ell_T (\mu,H) - \chi (\rho) \int_0^T \langle (-\mathcal{A}) H_s, H_s \rangle ds \Big\}.\]
The initial rate functional $Q_{\rm ini}$, which acts on  $\mu_0 \in  \mathcal{S}^\prime (\R^d)$, is defined as
\[Q_{\rm ini} (\mu_0) :=  \sup_{H \in \mathcal{C}_c^\infty (\R^d)} \Big\{  \langle \mu_0,H \rangle - \frac{\chi (\rho)}{2}\|H\|_{L^2 (\R^d)}^2 \Big\}.\]
The moderate deviation functional $Q$ is defined as $Q=Q_{\rm dym} + Q_{\rm ini}$.

\begin{proposition}\label{prop: yN mdp}
As $N \rightarrow \infty$, the sequence of processes $\{\mathcal{Y}^N_t / \beta_N, 0 \leq t \leq T\}_{N \geq 1}$ and $\{\mathcal{Y}_t / \beta_N, 0 \leq t \leq T\}_{N \geq 1}$ satisfies the moderate deviation principles in the space $ \mathcal{D} ([0,T], \mathcal{S}^\prime (\R^d))$ with decay rate $\beta_N^2$ and with rate function $Q$.
\end{proposition}

\begin{remark}
	Moderate deviations from hydrodynamic limits were first investigated by Gao and Quastel in \cite{gao2003moderate}. The results were extended to more general interacting particle systems recently by the authors in \cite{xue2024nonequilibrium,xue2021moderate,zhao2025moderate,Zhao2026mdpreaction}, both in the equilibrium and nonequilibrium setting. Following the proofs in the above papers, one can easily prove the moderate deviation principles for the process $\{\mathcal{Y}^N_t / \beta_N, 0 \leq t \leq T\}$. Since the process $\{\mathcal{Y}_t / \beta_N, 0 \leq t \leq T\}$ is Gaussian, by using the exponential martingale method, one can also prove the moderate deviation principles for the process $\mathcal{Y}_\cdot$ directly, see \cite[Chapter 10]{klscaling} for example. For the above reasons, the proof of the last proposition is omitted here.
\end{remark}

\subsection{A super-exponential estimate}\label{subsec sup exp} In the rest of this section, we focus on the case $d=1, \alpha > 1$.  Let $K: \R \rightarrow \R$ be a standard mollifier, that is, $K$ is some smooth function such that
\[K \geq 0, \quad {\rm supp} (K) \subset (-1,1),\quad \int_{\R} K(u) du = 1.\]
For any $\varepsilon > 0$, set
\[K_\varepsilon (u) = \varepsilon^{-1} K (u/\varepsilon), \quad \iota_\varepsilon (u) = \varepsilon^{-1} \mathbf{1} \{ 0 < u \leq \varepsilon \}\]
 for $u \in \R$. Finally, denote by $\psi_\varepsilon = K_\varepsilon * \iota_\varepsilon$ the convolution of $K_\varepsilon$ and $\iota_\varepsilon$. Note that $\psi_\varepsilon \in \mathcal{C}_c^\infty (\R)$ and that
 \begin{equation}\label{psi varepsilon}
\lim_{\varepsilon \rightarrow 0} \|\psi_\varepsilon - \iota_\varepsilon\|_{L^2 (\R)}^2 = 0.
 \end{equation}

 The main aim of this subsection is to prove the following super-exponential estimate, which relates the occupation time to the density fluctuation field at the level of moderate deviations.

 \begin{lemma}\label{lem superexponential estimate}
 For any $\delta > 0$,
 \[\limsup_{\varepsilon \rightarrow 0}\,\limsup_{N \rightarrow \infty}\, \frac{1}{a_N^2} \log \mathbb{P}_\rho \Big(\sup_{0 \leq t \leq T}\Big|  \Gamma^N (t) - \frac{1}{a_N \sigma_N \theta_N^{1/2}}\int_0^{tN}  \mathcal{Y}^N_{s/N} (\psi_\varepsilon) ds \Big| > \delta \Big) = - \infty. \]
 \end{lemma}

 \begin{proof}
 By the definition of $\Gamma^N (t)$ and the exponential Markov inequality, it suffices to show that, for any $M > 0$,
  \[\limsup_{\varepsilon \rightarrow 0}\,\limsup_{N \rightarrow \infty}\, \frac{1}{a_N^2} \log \mathbb{E}_\rho \Big(\exp \Big\{ \sup_{0 \leq t \leq T}\Big|  \frac{a_N M}{\sigma_N}\int_0^{tN} \bar{\eta}_s (0) - \frac{1}{\theta_N^{1/2}}\mathcal{Y}^N_s (\psi_\varepsilon) ds \Big| \Big\} \Big) = 0. \]
  Observe that
  \[\bar{\eta}_s^{\varepsilon \theta_N} (0) = \frac{1}{\theta_N^{1/2}} \mathcal{Y}^N_{s/N} (\iota_\varepsilon).\]
      Thus, by Cauchy-Schwarz inequality, it suffices to prove the following two estimates: for any $M > 0$,
  \begin{align}
  	\limsup_{\varepsilon \rightarrow 0}\,\limsup_{N \rightarrow \infty}\,	\frac{1}{a_N^2} \log \mathbb{E}_\rho \Big(\exp \Big\{ \sup_{0 \leq t \leq T}\Big|  \frac{a_N M}{\sigma_N}\int_0^{tN} \bar{\eta}_s (0) - \bar{\eta}_s^{\varepsilon \theta_N} (0)  ds \Big| \Big\} \Big) = 0,\label{cs1}\\
  \limsup_{\varepsilon \rightarrow 0}\,\limsup_{N \rightarrow \infty}\,	\frac{1}{a_N^2} \log \mathbb{E}_\rho \Big(\exp \Big\{ \sup_{0 \leq t \leq T}\Big|  \frac{a_N M}{\sigma_N \theta_N^{1/2}}\int_0^{tN} \mathcal{Y}^N_{s/N} (\iota_\varepsilon) - \mathcal{Y}^N_{s/N} (\psi_\varepsilon)  ds \Big| \Big\} \Big) = 0.\label{cs2}
  \end{align}
  For \eqref{cs1}, we can first use Garsia-Rodemich-Rumsey inequality as in  Subsection \ref{sec exponential tightness} to remove the supermum over time inside the exponential, then use  Lemma \ref{lemma ineqn 1}, and finally bound the expression on the left hand side by
  \[\frac{C}{a_N^2} \Big( 1 +\frac{M^2 a_N^2T N }{\sigma_N^2} g_{d,\alpha} (\varepsilon \theta_N) \Big) \leq C  (o_N (1) + M^2 T o_{\varepsilon} (1))\]
  where $\lim_{\varepsilon \rightarrow 0} o_{\varepsilon} (1) = 0$ and $\lim_{N \rightarrow \infty} o_{N} (1) = 0$. Since the process is stationary in time, together with Jensen's inequality, we bound the term on the left hand side of \eqref{cs2} by
\[\frac{1}{a_N^2} \log \mathbb{E}_\rho \Big(\exp \Big\{ \frac{a_N M T N}{\sigma_N \theta_N^{1/2}} \Big|  \mathcal{Y}^N_{0} (\iota_\varepsilon) - \mathcal{Y}^N_{0} (\psi_\varepsilon)   \Big|  \Big\} \Big).\]
 Using the basic inequality $e^{|x|} \leq e^{x} + e^{-x}$, we can remove the above absolute value, and bound the last term by
 \[\frac{C M^2 T^2 N^2}{\sigma_N^2 \theta_N} \|\psi_\varepsilon - \iota_\varepsilon\|_{L^2 (\R)}^2.\]
 We conclude the proof by noting that $N^2 / (\sigma_N^2 \theta_N)$ has order one and using \eqref{psi varepsilon}.
 \end{proof}

 \subsection{Finite-dimensional upper bound}\label{subsec fbm upper} In this subsection, we prove the MDP upper bound for the sequence $\{\Gamma^N\}_{N \geq 1}$ in the sense of finite dimensional distributions. Since the sequence is exponentially tight, we only need to consider the upper bound over compact sets in $\R^k$ for any positive integer $k$.  Since any  set in $\R^k$ is compact if and only if it is closed and bounded, we let $F_i \subset \R$ be closed and bounded for $1 \leq i \leq k$. Fix a sequence of times $\{t_i\}_{1 \leq i \leq k}$ such that $t_i \neq t_j$ for $i \neq j$ and $0 < t_i \leq T$ for $1 \leq i \leq k$. The following is the main result of this subsection.

 \begin{proposition}\label{prop: finite up mdp}
 Let $\Sigma = (\Sigma(i,j))_{1 \leq i,j \leq k}$ be the matrix with entries given by
 \[\Sigma(i,j) = \begin{cases}
 \frac{1}{2} \big(t_i^{2-\frac{1}{\alpha}} + t_j^{2-\frac{1}{\alpha}} - |t_i-t_j|^{2-\frac{1}{\alpha}}\big), \quad &\text{if} \quad 1 < \alpha < 2;\\
  \frac{1}{2} \big(t_i^{3/2} + t_j^{3/2} - |t_i-t_j|^{3/2}\big), \quad &\text{if}  \quad \alpha \geq 2.
 \end{cases}\]
 Then,
 \[\limsup_{N \rightarrow \infty} \frac{1}{a_N^2} \log \mathbb{P}_\rho \Big(\Gamma^N (t_i) \in F_i, 1 \leq i \leq k\Big) \leq  - \inf \Big\{ \frac{1}{2} \bm{\gamma}^{\rm T} \Sigma^{-1} \bm{\gamma} : \gamma_i \in F_i, 1 \leq i \leq k\Big\},\]
 where $\bm{\gamma} = (\gamma_1,\gamma_2,\ldots,\gamma_k)^{\rm T}$.
 \end{proposition}

 \begin{proof} The proof of the proposition is divided into several steps.
 	
 {\it Step 1.} For any $\delta > 0$ and any set $F \subset \R$, let $F^\delta$ be the $\delta$-dilation of the set $F$, that is,
 	\[F^\delta = \{x: |x-y| \leq \delta\;\text{for some}\; y \in F\}.\]
 	Recall Lemma \ref{lem superexponential estimate}. Rewrite
 	\begin{align*}
 		\frac{1}{a_N\sigma_N\theta_N^{1/2}} \int_0^{tN} \mathcal{Y}^N_{s/N} (\psi_\varepsilon) ds = 	\frac{N}{a_N\sigma_N\theta_N^{1/2}} \int_0^{t} \mathcal{Y}^N_{s} (\psi_\varepsilon) ds = \frac{1}{a_N} \int_0^{t} \mathcal{Y}^N_{s} (\psi_\varepsilon) ds
 	\end{align*}
 	since $\sigma_N \theta_N^{1/2} = N$ if $d=1,\alpha > 1$. Then, we bound
 	\begin{multline}\label{upper1}
 		\limsup_{N \rightarrow \infty} \frac{1}{a_N^2} \log \mathbb{P}_\rho \Big(\Gamma^N (t_i) \in F_i, 1 \leq i \leq k\Big) \\
 		\leq \limsup_{\varepsilon \rightarrow 0}\,\limsup_{N \rightarrow \infty} \frac{1}{a_N^2} \log \mathbb{P}_\rho \Big(\int_0^{t_i} \frac{1}{a_N} \mathcal{Y}^N_s (\psi_\varepsilon) ds  \in F_i^\delta, 1 \leq i \leq k\Big)
 	\end{multline}
 	for any $\delta > 0$. Since $1 \ll a_N \ll N/\sigma_N = \theta_N^{1/2}$, the sequence $\{a_N\}_{N \geq 1}$ satisfies the assumption \eqref{beta N} for $\{\beta_N\}_{N \geq 1}$. Thus, by Proposition \ref{prop: yN mdp} and the contraction principle, we bound \eqref{upper1} from above by
 	\begin{equation}\label{upper2}
 	-	\limsup_{\varepsilon \rightarrow 0} \inf \Big\{ Q(\mu): \int_0^{t_i} \langle \mu_s, \psi_\varepsilon\rangle ds \in F_i^\delta, 1 \leq i \leq k\Big\}
 	\end{equation}
 	for any $\delta > 0$.
 	
% 	Let $\mu^\varepsilon_s$ be the convolution of $\mu_s$ with $\psi_\varepsilon (-\cdot)$. Then, $\langle \mu_s, \psi_\varepsilon\rangle = \mu^\varepsilon_s (0)$. Since the rate function $Q$ is convex, $Q(\mu^\varepsilon) \leq Q (\mu)$, where $\mu^\varepsilon = (\mu^\varepsilon_s)_{0 \leq s \leq T}$. Thus,  \eqref{upper2} is bounded from above by
% 	\begin{equation}\label{upper3}
% 		-	\limsup_{\varepsilon \rightarrow 0} \inf \Big\{ Q(\mu^\varepsilon): \int_0^{t_i} \mu^\varepsilon_s (0) ds \in F_i^\delta, 1 \leq i \leq k\Big\}
% 	\end{equation}
% 	for any $\delta > 0$.

{\it Step 2.} We claim that, for any $\varepsilon > 0$ and for any $\delta > 0$, the infimum in \eqref{upper2} equals
\begin{equation}
	\inf \Big\{ \frac{1}{2} \bm{\gamma}^{\rm T} \Sigma_\varepsilon^{-1} \bm{\gamma}: \gamma_i \in F_i^\delta, 1 \leq i \leq k  \Big\},
\end{equation}
where $\Sigma_\varepsilon$ is the $k \times k$ matrix with $(i,j)$-entry given by
\[\Sigma_\varepsilon (i,j) = {\rm Cov} \Big(\int_0^{t_i} \mathcal{Y}_s (\psi_\varepsilon) ds, \int_0^{t_j} \mathcal{Y}_s (\psi_\varepsilon) ds\Big),\]
with the process $\mathcal{Y}_\cdot$ being the unique solution the  Ornstein-Uhlenbeck process \eqref{ou}. Indeed, one one hand, by contraction principle and Proposition \ref{prop: yN mdp}, the sequence of vectors
\begin{equation}\label{vectors}
	\Big\{ \frac{1}{a_N} \int_0^{t_i} \mathcal{Y}_s (\psi_\varepsilon) ds, 1 \leq i \leq k\Big\}_{N \geq 1}
\end{equation}
satisfies the MDP with decay rate $a_N^2$ and with rate functional
\[\inf \Big\{ Q(\mu): \int_0^{t_i} \langle \mu_s,\psi_\varepsilon\rangle ds = \gamma_i, \;1 \leq i \leq k \Big\}.\]
On the other hand, since the vectors in \eqref{vectors} are Gaussian, they satisfies the MDP with with decay rate $a_N^2$ and with rate functional $(1/2) \bm{\gamma}^{\rm T} \Sigma_\varepsilon^{-1} \bm{\gamma}$. The claim follows directly from the uniqueness of the rate functional.

{\it Step 3.}  We claim that, for any $1 \leq i,j \leq k$,
\begin{equation}\label{sigma epsilon converge}
	\lim_{\varepsilon \rightarrow 0} \Sigma_\varepsilon (i,j) = \Sigma (i,j).
\end{equation}

We first use \eqref{sigma epsilon converge} to conclude the proof of the proposition. It is straightforward to show that
\begin{multline}\label{upper3}
\limsup_{\varepsilon \rightarrow 0} \inf \Big\{ \frac{1}{2} \bm{\gamma}^{\rm T} \Sigma_\varepsilon^{-1} \bm{\gamma}: \gamma_i \in F_i^\delta, 1 \leq i \leq k  \Big\} \\
\leq \inf \Big\{ \frac{1}{2} \bm{\gamma}^{\rm T} \Sigma^{-1} \bm{\gamma}: \gamma_i \in F_i^\delta, 1 \leq i \leq k  \Big\}.
\end{multline}
To show the opposite direction, for any $\varepsilon^\prime > 0$, we  choose $\varepsilon_0$ small enough such that, for any $\varepsilon < \varepsilon_0$ and for all $1 \leq i,j \leq k$,
\[|\Sigma_\varepsilon (i,j) - \Sigma (i,j)| \leq \varepsilon^\prime.\]
Let $\bm{\zeta} = \bm{\zeta} (\varepsilon^\prime,\varepsilon) \in F_1^\delta \times \ldots \times F_k^\delta$ be such that
\[\frac{1}{2} \bm{\zeta}^{\rm T} \Sigma_\varepsilon^{-1} \bm{\zeta} \leq  \inf \Big\{ \frac{1}{2} \bm{\gamma}^{\rm T} \Sigma_\varepsilon^{-1} \bm{\gamma}: \gamma_i \in F_i^\delta, 1 \leq i \leq k  \Big\} + \varepsilon^\prime.\]
Since the $F_i$'s  are bounded,
\[\frac{1}{2} \bm{\zeta}^{\rm T} \Sigma_\varepsilon^{-1} \bm{\zeta} \geq \frac{1}{2} \bm{\zeta}^{\rm T} \Sigma^{-1} \bm{\zeta} - C \varepsilon^\prime \geq \inf \Big\{ \frac{1}{2} \bm{\gamma}^{\rm T} \Sigma^{-1} \bm{\gamma}: \gamma_i \in F_i^\delta, 1 \leq i \leq k  \Big\} - C \varepsilon^\prime.\]
Thus,
\begin{multline*}
	\liminf_{\varepsilon \rightarrow 0} \inf \Big\{ \frac{1}{2} \bm{\gamma}^{\rm T} \Sigma_\varepsilon^{-1} \bm{\gamma}: \gamma_i \in F_i^\delta, 1 \leq i \leq k  \Big\} \\
	\geq \inf \Big\{ \frac{1}{2} \bm{\gamma}^{\rm T} \Sigma^{-1} \bm{\gamma}: \gamma_i \in F_i^\delta, 1 \leq i \leq k  \Big\} - (C+1) \varepsilon^\prime.
\end{multline*}
Letting $\varepsilon^\prime \rightarrow 0$, together with \eqref{upper3},
\[	\lim_{\varepsilon \rightarrow 0} \inf \Big\{ \frac{1}{2} \bm{\gamma}^{\rm T} \Sigma_\varepsilon^{-1} \bm{\gamma}: \gamma_i \in F_i^\delta, 1 \leq i \leq k  \Big\}
= \inf \Big\{ \frac{1}{2} \bm{\gamma}^{\rm T} \Sigma^{-1} \bm{\gamma}: \gamma_i \in F_i^\delta, 1 \leq i \leq k  \Big\}. \]
We conclude the proof of proposition by recalling \eqref{upper2}.

It remains to prove \eqref{sigma epsilon converge}. We only deal with the case of $1<\alpha<2$ since the other case follows from a similar argument. For $1<\alpha<2$, we have
\begin{equation}\label{equ covariance of ou}
{\rm Cov}\left(\mathcal{Y}_t(H), \mathcal{Y}_s(G)\right)=\chi(\rho)\langle \mathcal{P}_{t-s}H, G \rangle
\end{equation}
for any $0\leq s\leq t$ and $G, H\in \mathcal{S}(\mathbb{R})$, where $\langle H, G \rangle=\int_{\mathbb{R}}G(u)H(u)du$ and $\{\mathcal{P}_t\}_{t\geq 0}$ is the Markov semi-group with respect to $\mathcal{A}$, i.e.,
\[
\mathcal{P}_tf(u)=\mathbb{E}\left(f(X_t)\Big|X_0=u\right),
\]
where $\{X_t\}_{t\geq 0}$ is the stable process with generator $\mathcal{A}$.  A detailed check of \eqref{equ covariance of ou} is given later. By \eqref{equ covariance of ou} and the bilinear property of the covariance, for $t_i\leq t_j$,
\begin{align}\label{equ 5.12 two}
\Sigma_\epsilon(i, j)=&\chi(\rho)\int_{t_i}^{t_j}\left(\int_0^{t_i}\langle \mathcal{P}_{s-r}\psi_\epsilon, \psi_\epsilon\rangle dr\right)ds+2\chi(\rho)\int_0^{t_i}\left(\int_0^s\langle \mathcal{P}_{r}\psi_\epsilon, \psi_\epsilon\rangle dr\right)ds.
\end{align}
By \eqref{psi varepsilon} and Cauchy-Schwarz inequality,
\begin{align*}
\lim_{\epsilon\rightarrow 0}\int_0^{t_i}\left(\int_0^s\langle \mathcal{P}_{r}\psi_\epsilon, \psi_\epsilon\rangle dr\right)ds
=\lim_{\epsilon\rightarrow 0}\int_0^{t_i}\left(\int_0^s\langle \mathcal{P}_{r}\iota_\varepsilon, \iota_\varepsilon\rangle dr\right)ds.
\end{align*}
According to the definition of $\mathcal{P}_r$ and $\iota_\varepsilon$,
\[
\langle \mathcal{P}_{r}\iota_\varepsilon, \iota_\varepsilon\rangle=\frac{1}{\varepsilon^2}\int_0^\epsilon\mathbb{P}\left(0\leq X_r\leq \varepsilon\big|X_0=u\right)du.
\]
Hence,
\[
\lim_{\epsilon\rightarrow+\infty}\langle \mathcal{P}_{r}\iota_\varepsilon, \iota_\varepsilon\rangle=f_r(0),
\]
where $f_r$ is the probability density of $X_r$ conditioned on $X_0=0$. According to the self-similarity of the stable process, $\frac{1}{r^{\frac{1}{\alpha}}}X_r$ and $X_1$ have the same distribution. Hence,
\[
f_r(0)=f_1(0)r^{-\frac{1}{\alpha}}.
\]
Therefore,
\begin{align}\label{equ 5.13}
\lim_{\epsilon\rightarrow 0}\int_0^{t_i}\left(\int_0^s\langle \mathcal{P}_{r}\psi_\epsilon, \psi_\epsilon\rangle dr\right)ds
&=\int_0^{t_i}\left(\int_0^sf_r(0)dr\right)ds\\
&=f_1(0)\int_0^{t_i}\left(\int_0^sr^{-\frac{1}{\alpha}}dr\right)ds=\frac{\alpha^2f_1(0)}{(\alpha-1)(2\alpha-1)}t_i^{2-\frac{1}{\alpha}}.\notag
\end{align}
According to a similar argument,
\begin{align}\label{equ 5.14}
\lim_{\epsilon\rightarrow 0}\int_{t_i}^{t_j}\left(\int_0^{t_i}\langle \mathcal{P}_{s-r}\psi_\epsilon, \psi_\epsilon\rangle dr\right)ds
&=f_1(0)\int_{t_i}^{t_j}\left(\int_0^{t_i}(s-r)^{-\frac{1}{\alpha}} dr\right)ds \\
&=\frac{\alpha^2f_1(0)}{(\alpha-1)(2\alpha-1)}\left(t_j^{2-\frac{1}{\alpha}}-t_i^{2-\frac{1}{\alpha}}-(t_j-t_i)^{2-\frac{1}{\alpha}}\right) \notag.
\end{align}
In conclusion, \eqref{sigma epsilon converge} follows from \eqref{equ 5.12 two}, \eqref{equ 5.13} and \eqref{equ 5.14}.

At last, we check \eqref{equ covariance of ou}. By solving \eqref{ou} via the integrating factor method, we have
\[
\mathcal{Y}_t(H)=\mathcal{Y}_0(H)+\left(\int_0^t\mathcal{P}_{t-s}\sqrt{-2\chi(\rho)\mathcal{A}}d\mathcal{M}_s\right)(H)
\]
for any $H\in \mathcal{S}(\mathbb{R})$. Hence, for $0\leq s\leq t$,
\begin{align*}
{\rm Cov}(\mathcal{Y}_t(H), \mathcal{Y}_s(G))&=\chi(\rho)\langle \mathcal{P}_tH, \mathcal{P}_sG \rangle+\chi(\rho)\int_0^s\langle\mathcal{P}_{t-r}(-\mathcal{A})H, \mathcal{P}_{s-r}G\rangle dr\\
&\text{\quad}+\chi(\rho)\int_0^s\langle\mathcal{P}_{t-r}H, \mathcal{P}_{s-r}(-\mathcal{A})G\rangle dr.
\end{align*}
Let $\mathcal{V}_r=\langle \mathcal{P}_{t-r}H, \mathcal{P}_{s-r}G \rangle$. According to the definition of $\mathcal{P}_t$,
\[
\frac{d}{dt}\mathcal{P}_t=\mathcal{P}_t\mathcal{A}
\]
and hence
\[
\frac{d\mathcal{V}_r}{dr}=-\langle \mathcal{P}_{t-r}\mathcal{A}H, \mathcal{P}_rG \rangle-\langle \mathcal{P}_{t-r}H, \mathcal{P}_{s-r}\mathcal{A}G \rangle.
\]
Therefore,
\begin{align*}
{\rm Cov}(\mathcal{Y}_t(H), \mathcal{Y}_s(G))&
=\chi(\rho)\left(\mathcal{V}_0+\int_0^s\frac{d}{dr}\mathcal{V}_rdr\right)\\
&=\chi(\rho)\mathcal{V}_s=\chi(\rho)\langle \mathcal{P}_{t-s}H, G \rangle,
\end{align*}
and hence \eqref{equ covariance of ou} holds.
\end{proof}

 \subsection{Finite-dimensional lower bound}\label{subsec fbm low} As in the last subsection, we fix a positive integer $k$ and  a sequence of times $\{t_i\}_{1 \leq i \leq k}$ such that $t_i \neq t_j$ for $i \neq j$ and $0 < t_i \leq T$ for $1 \leq i \leq k$. Let $O_i \subset \R$ be open for $1 \leq i \leq k$.  The following result concerns about the finite-dimensional lower bound of the moderate deviation principles.

  \begin{proposition}\label{prop finite lower mdp}
Recall the definition of $\Sigma$ from Proposition \ref{prop: finite up mdp}. Then,
   \[\liminf_{N \rightarrow \infty} \frac{1}{a_N^2} \log \mathbb{P}_\rho \Big(\Gamma^N (t_i) \in O_i, 1 \leq i \leq k\Big) \geq  - \inf \Big\{ \frac{1}{2} \bm{\gamma}^{\rm T} \Sigma^{-1} \bm{\gamma} : \gamma_i \in O_i, 1 \leq i \leq k\Big\},\]
  where $\bm{\gamma} = (\gamma_1,\gamma_2,\ldots,\gamma_k)^{\rm T}$.
  \end{proposition}

  \begin{proof}
  Choose any $\gamma_i \in O_i$ for $1 \leq i \leq k$.  Let $\delta > 0$ be small enough such that $(\gamma_i-2\delta,\gamma_i + 2 \delta) \subset O_i$ for all $1 \leq i \leq k$.  Then,
  \begin{align*}
  \liminf_{N \rightarrow \infty} &\frac{1}{a_N^2} \log \mathbb{P}_\rho \Big(\Gamma^N (t_i) \in O_i, 1 \leq i \leq k\Big)  \\
  &\geq  \liminf_{N \rightarrow \infty} \frac{1}{a_N^2} \log \mathbb{P}_\rho \Big(\Gamma^N (t_i) \in (\gamma_i-2\delta,\gamma_i+2\delta), 1 \leq i \leq k\Big)\\
  & \geq \limsup_{\varepsilon \rightarrow 0} \liminf_{N \rightarrow \infty} \frac{1}{a_N^2} \log \mathbb{P}_\rho \Big(\int_0^{t_i} \frac{1}{a_N}\mathcal{Y}^N_s (\psi_\varepsilon) ds \in (\gamma_i-\delta,\gamma_i+\delta), 1 \leq i \leq k\Big)\\
  &\geq - \liminf_{\varepsilon \rightarrow 0} \inf \Big\{ \frac{1}{2} \bm{\zeta}^{\rm T} \Sigma_\varepsilon^{-1} \bm{\zeta}: \zeta_i \in (\gamma_i - \delta, \gamma_i+\delta), 1 \leq i \leq k\Big\}\\
  & \geq - \liminf_{\varepsilon \rightarrow 0} \frac{1}{2} \bm{\gamma}^{\rm T} \Sigma_\varepsilon^{-1} \bm{\gamma}\\
  &= -  \frac{1}{2} \bm{\gamma}^{\rm T} \Sigma^{-1} \bm{\gamma}.
  \end{align*}
  Above, in the second inequality, we used Lemma \ref{lem superexponential estimate}; in the third inequality, we used Proposition \ref{prop: yN mdp}; in the last identity, we used \eqref{sigma epsilon converge}. We conclude the proof of the lower bound by optimizing over $\gamma_i \in O_i$ for $1 \leq i \leq k$.
  \end{proof}

\subsection{Sample path MDP}\label{subsec fbm path} Now, we are ready to prove Theorem \ref{thm mdp occu} for the case $d=1, \alpha > 1$. Since the sequence $\{\Gamma^N\}_{N \geq 1}$ is exponentially tight and satisfies the MDP in the sense of finite dimensional distributions, by \cite[Theorem 4.28]{feng2006large}, it satisfies the sample path MDP with rate functional
\begin{equation*}
\widetilde{\mathcal{I}}_{1,\alpha} (\gamma):=	\inf \Big\{ \frac{1}{2} \bm{\gamma}^{\rm T} \Sigma^{-1} \bm{\gamma}: \bm{\gamma} = (\gamma (t_1), \ldots, \gamma (t_k)), \; t_1, \ldots, t_k \in [0,T],\; k \geq 1\Big\}
\end{equation*}
for $\gamma \in \mathcal{C} ([0,T])$. Since the fractional Brownian motion is Gaussian, using \cite[Theorem 4.28]{feng2006large} again, the fractional Brownian motion $\{a_N^{-1} \mathbb{B}_H (\cdot)\}$ also satisfies the
sample path MDP with rate functional  $\widetilde{\mathcal{I}}_{1,\alpha}$, where $H = 3/4$ for $\alpha \geq 2$ and $H = 1 - 1/(2\alpha)$ for $1 < \alpha < 2$. However, it is also known that  the fractional Brownian motion $\{a_N^{-1} \mathbb{B}_H (\cdot)\}$ satisfies the sample path MDP with rate functional  $\mathcal{I}_{1,\alpha}$, see \cite{deuschel1989large} for example. By the uniqueness of the rate functional, we must have $\widetilde{\mathcal{I}}_{1,\alpha} = \mathcal{I}_{1,\alpha}$, thus concluding the proof.

\;

{\bf Declaration of A. I. use.}  The results of this article were first reported in 2025 at the 23rd Symposium Stochastic Analysis on Large Scale Interacting Systems at Tokyo University, Japan. At that time, the proof for the flow lemma in the case $d=1, \alpha = 2$ was missing. This case was completed with the help of A.I.  The authors take full responsibility for the article.

\;

{\bf Acknowledgement.} The project is supported by the National Natural Science Foundation of China with grant numbers 12401168 and 12371142.

\bibliographystyle{plain}
\bibliography{bibliography.bib}
\end{document}